\documentclass[11pt]{amsart}

\usepackage[margin=1in]{geometry}
\usepackage{amsmath,amssymb,amsthm,mathtools}
\usepackage{mathptmx}
\usepackage[T1]{fontenc}
\usepackage{enumitem}
\usepackage{booktabs}
\usepackage[colorlinks=true,linkcolor=blue,citecolor=blue,urlcolor=blue]{hyperref}

\numberwithin{equation}{section}
\newtheorem{theorem}{Theorem}[section]
\newtheorem{proposition}[theorem]{Proposition}
\newtheorem{lemma}[theorem]{Lemma}

\newtheorem*{theoremA}{Theorem A}
\newtheorem*{theoremB}{Theorem B}
\newtheorem*{theoremC}{Theorem C}
\newtheorem*{theoremD}{Theorem D}
\newtheorem*{theoremE}{Theorem E}
\theoremstyle{definition}
\newtheorem{definition}[theorem]{Definition}
\newtheorem{example}[theorem]{Example}
\theoremstyle{remark}
\newtheorem{remark}[theorem]{Remark}

\newcommand{\N}{\mathbb{N}}
\newcommand{\R}{\mathbb{R}}

\newcommand{\E}{\mathbb{E}}
\renewcommand{\P}{\mathbb{P}}
\newcommand{\eps}{\varepsilon}

\newcommand{\cG}{\mathcal{G}}
\newcommand{\cK}{\mathcal{K}}
\newcommand{\cM}{\mathcal{M}}
\newcommand{\cN}{\mathcal{N}}
\newcommand{\cR}{\mathcal{R}}
\newcommand{\cS}{\mathcal{S}}
\newcommand{\one}{\mathbf{1}}
\newcommand{\phys}{\mathrm{phys}}

\title[Commitment depth in stochastic reaction networks]{Commitment depth and the lifetime of nearly irreversible decisions in stochastic reaction networks}

\author{Sibo Peng}
\address{Huazhong University of Science and Technology, Wuhan 430074, Hubei, China}
\email{kuhaizhongdebailanren@gmail.com}

\author{Chen Deng}
\address{Huazhong University of Science and Technology, Wuhan 430074, Hubei, China}
\email{sunnyorange.andrew@gmail.com}

\author{Yuntao Zou}
\address{Huazhong University of Science and Technology, Wuhan 430074, Hubei, China}
\email{zouyuntao@hust.edu.cn}

\author{Ruixuan Li}
\address{Huazhong University of Science and Technology, Wuhan 430074, Hubei, China}
\email{rxli@hust.edu.cn}

\date{\today}


\begin{document}

\begin{abstract}
Models of biochemical decisions often contain irreversible reactions, although the underlying chemistry is reversible. We add to every irreversible reaction of a stochastic mass-action network its reverse reaction, with rate constant $\eps$ times a fixed positive number, and ask how long a state that is closed for the unperturbed dynamics survives. The relevant quantity is the commitment depth $k$: the least number of reverse reactions on a path that leaves a prescribed neighbourhood of a closed class $C$. It is the value of a shortest-path problem with costs $0$ and $1$ on the transition graph. When the neighbourhood is finite, the mean exit time is of order $\eps^{-k}$; this is a special case of Freidlin--Wentzell theory.

Our first main result extends the law to the infinite state spaces of gene-regulatory models. Suppose that a finite switch modulates a weakly reversible expression network whose rate constants are bounded above and below, and that switch reactions do not change the expression counts. Then the mean exit time from every fixed committed state is of order $\eps^{-k}$. The proof makes the shell construction of our proof of the Anderson--Kim conjecture uniform in $\eps$. Without the switch structure, weak reversibility of the dynamics inside $C$ and polynomial excursion bounds give the same scale for typical exit times, and a polynomial Lyapunov condition extends it to the mean.

The depth law fails without such control. A depth-two network has mean exit time at least $\exp(c/\eps)$, whereas its typical exit times are of order $\eps^{-2}$. In a two-state switch with fixed rate constants, a single comparison of two rate constants separates mean lifetimes of order $\eps^{-2}$ from lifetimes with $\eps\log T\to I>0$; on the boundary between the two regimes the exponent of $1/\eps$ can differ from the depth. For networks that reduce to one unbounded copy number we give matching polynomial and exponential criteria in terms of an exact birth--death trace chain. Finally, detailed balance with equilibrium activities bounded uniformly in $\eps$ forces polynomial mean lifetimes, and this fails when an activity diverges.
\end{abstract}

\maketitle

\section{Introduction}\label{sec:intro}

Mathematical models of cell-fate decisions, of multisite modification and of molecular memory usually contain irreversible reactions. Apoptosis, sporulation and the G1/S transition are modelled with steps that are never undone, and transcription is written as $G\to G+M$ without the reverse step. Each elementary chemical reaction nevertheless has a reverse reaction, whose rate constant is fixed by the free-energy difference and is often very small. This paper asks what the omitted reverse steps do to a decision that the model treats as permanent.

We work with stochastic mass-action kinetics in a fixed volume. Let $\cN_0$ be a finite reaction network and add to each irreversible reaction its reverse, with rate constant $\eps\bar\kappa_r$ for fixed $\bar\kappa_r>0$. The completed network $\cN_\eps$ is reversible, hence weakly reversible, so by our proof of the Anderson--Kim conjecture \cite{AK18,PDZ1} every closed class of $\cN_\eps$ is positive recurrent for every $\eps>0$. A state that is closed for $\cN_0$ is therefore left eventually. The question is how long this takes as $\eps\downarrow0$.

\subsection*{Commitment depth}
Let $Q_\eps=Q_0+\eps Q_1$ be the generator of $\cN_\eps$ and let $C$ be a closed communicating class of $Q_0$, the committed set. A transition $y\to z$ has cost $0$ if $Q_0(y,z)>0$ and cost $1$ if only $Q_1$ produces it. Write $d_C(y)$ for the least cost of a path from $C$ to $y$, put $S_j=\{d_C\le j\}$, and fix $k\ge1$ with $S_k\ne S_{k-1}$. Let $T$ be the exit time from $S=S_{k-1}$. We call $k$ the \emph{commitment depth}: every path from $C$ out of $S$ uses at least $k$ reverse reactions. It is computed by a shortest-path search with $0$--$1$ costs on the reaction table, and for switch structures by a search on a finite graph (Proposition~\ref{prop:switchgraph}). In a multisite modification whose intermediates are each pushed forward, $k$ is the number of sites. In a positive-feedback switch $A+B\to2B$ with $n$ molecules, $k=n-1$.

If $S$ is finite and $C$ is the only closed class of $Q_0$ in $S$, then $\E_xT\asymp\eps^{-k}$ (Theorem~\ref{thm:finite}). This is a special case of the theory of finite Markov chains with rare transitions \cite{FW12,OV05,You93}; the depth is the resistance of the escape. The interest lies in infinite state spaces. After a decision the regulated genes are still expressed, so $C$ is infinite and the copy numbers are unbounded. The finite theory does not apply, and as we show, its conclusion can fail.

\subsection*{The depth law on infinite state spaces}
Our first main result concerns the standard form of gene-regulatory models: a finite switch, such as a promoter or a conserved enzyme, controlling the expression of free species.

\begin{theoremA}[Theorem~\ref{thm:switch}]
Suppose the state is $(s,u)$ with $s$ in a finite set of switch configurations, that switch reactions do not change $u$ and have polynomially bounded rates, and that in every configuration the reactions changing $u$ form one common weakly reversible network whose rate constants lie in a fixed interval $[\underline\kappa,\overline\kappa]\subset(0,\infty)$. Suppose every state of $S$ has a $Q_0$-path to $C$. Then for every fixed $x\in C$ there are $0<c_x\le C_x<\infty$ with
\[
c_x\eps^{-k}\le\E_xT\le C_x\eps^{-k}
\]
for all small $\eps>0$, and $\log T/\log(1/\eps)\to k$ in probability.
\end{theoremA}

No degradation of individual species is assumed. A module in which two species are produced and cleared only in pairs is covered, while every exponential Lyapunov function fails for it (Example~\ref{ex:pair}). The proof rests on a version of the shell construction of \cite{PDZ1} whose constants do not depend on $\eps$ (Proposition~\ref{prop:U1}). The construction is the one that proves positive recurrence of weakly reversible networks, and here it supplies the uniform control of large excursions that the lifetime law needs.

Without the switch structure we prove a statement about typical lifetimes and a criterion for the mean.

\begin{theoremB}[Theorems~\ref{thm:typical} and~\ref{thm:lyapunov}]
Suppose the $Q_0$-reactions active in $C$ form a weakly reversible network and the unperturbed excursions from $S\setminus C$ satisfy polynomial occupation bounds of every order. Then $\eps^kT$ is tight and bounded away from zero in probability. If in addition there is a polynomially bounded $V\ge0$ with $Q_0V\le-1$ and $Q_1V\le B(-Q_0V)$ outside a finite subset of $S$, then $\E_xT\asymp\eps^{-k}$.
\end{theoremB}

The Lyapunov condition holds, for instance, whenever every unbounded species has its own clearance and no reaction that increases copy numbers needs two unbounded species to meet (Proposition~\ref{prop:E}).

\subsection*{Breakdown of the depth law}
Mean and typical lifetimes can separate.

\begin{theoremC}[Theorem~\ref{thm:ustar}]
There is a finite mass-action network satisfying the hypotheses of the first part of Theorem B with $k=2$, for which $\eps^2T$ is tight and bounded away from zero in probability, while $\liminf_{\eps\downarrow0}\eps\log\E_xT\ge\log5-1>0$.
\end{theoremC}

In this network a switch reaction changes a copy number. Far from the origin one reverse step raises the copy number, while lowering it again along the same branch takes two. Rare excursions into this region dominate the mean.

The lifetime can also be exponential for typical trajectories, and the boundary between the two regimes is set by rate constants rather than by the reaction graph.

\begin{theoremD}[Theorem~\ref{thm:dichotomy}]
Consider the switch $B\rightleftarrows A$ (rate constants $s$, $\eps\bar s$) with $B\rightleftarrows B+X$ ($a_0$, $\eps d_0$), $B+X\rightleftarrows B+2X$ ($a$, $c$) and $B+2X\rightleftarrows B+3X$ ($b$, $\eps d$), all coefficients fixed and positive, started from $A$ with one copy of $X$. The depth is $2$, and
\begin{itemize}[leftmargin=2em]
\item if $b<c$, then $\E T=\Theta(\eps^{-2})$;
\item if $b=c$, then $\E T$ is $\Theta(\eps^{-2})$, $\Theta(\eps^{-2}\log(1/\eps))$ or $\Theta(\eps^{-2-(a/c-1)/2})$ according as $a<c$, $a=c$ or $a>c$;
\item if $b>c$, then $\eps\log\E T\to I=(b-c-c\log(b/c))/d$ and $\eps\log T\to I$ in probability.
\end{itemize}
\end{theoremD}

The mechanism for $b>c$ is easy to state. Without reverse reactions, production of $X$ outruns its clearance at high copy number and $X$ grows without bound. The slow reverse reaction $B+3X\to B+2X$ is then the only brake. It creates a high-copy state near $(b-c)/(d\eps)$, and leaving the committed set requires $X$ to fall back to zero against this bias.

For networks that reduce to one unbounded copy number with finite blocks between consecutive levels we eliminate the blocks exactly and obtain a birth--death trace chain with a cost that restores physical time (Section~\ref{sec:onecount}). In this class the mean lifetime is polynomial if and only if the largest birth--death weight is (Theorem~\ref{thm:G2}), and two opposing biases on a band of levels of order $\eps^{-\gamma}$ force $\E T\ge\exp(c\eps^{-\gamma})$ (Theorem~\ref{thm:G1}). The same reduction handles a family with a driven cycle and an expression strength $\beta$ (Theorem~\ref{thm:lockin}). There the probability of reaching $1/\eps$ copies before leaving changes from exponentially small to nearly one when $\beta\eps$ crosses a threshold $\theta_*\in(0.0026,0.0027)$.

\subsection*{Thermodynamics}
It is natural to ask whether exponential lifetimes require a driven cycle.

\begin{theoremE}[Theorem~\ref{thm:balance} and Example~\ref{ex:divergent}]
If for each small $\eps$ the completed network satisfies detailed balance with equilibrium activities in $(0,M]^d$, where $M$ does not depend on $\eps$, then the mean exit time from every fixed state to every target reachable along a fixed finite path is at most a power of $1/\eps$. Without the uniform bound on the activities this fails: the detailed-balanced network $B\rightleftarrows A$, $B\rightleftarrows B+X$ with forward constants $1$ and reverse constants $\eps$ has $\E_{A_1}T=1/\eps+(1+1/\eps)(e^{1/\eps}-1)$.
\end{theoremE}

Whether bounded activities exist is a linear feasibility problem on the reaction graph (Proposition~\ref{prop:feasible}). The same bound excludes positive deterministic steady states that escape to infinity within a fixed stoichiometric compatibility class as $\eps\to0$ (Proposition~\ref{prop:det}). This relates to the question raised by Gorban, Mirkes and Yablonsky of whether bifurcations can occur at zero rate constants \cite{GMY13}. In the two-state family of Theorem~D such a steady state appears for $b\ge c$, but for $b=c$ the stochastic mean lifetime is still polynomial, so a diverging deterministic steady state alone does not produce an exponential lifetime.

\subsection*{Relation to other work}
Exit times of finite chains with rare transitions are governed by Freidlin--Wentzell $W$-graphs and resistance trees \cite{FW12,OV05,You93}; Theorem~\ref{thm:finite} is an instance. For reaction networks in the large-volume limit, Agazzi, Dembo and Eckmann prove Freidlin--Wentzell estimates with exponents in the volume \cite{ADE18}. Here the volume is fixed and the small parameter is the rate of the reverse reactions. Exact first-passage formulas for birth--death chains are classical \cite{DSS05,Nor97}, and the subcritical, critical and supercritical regimes of Theorem~D resemble those of birth--death processes with weak competition \cite{SS13}. What we add is the reduction from a reaction network with a fixed committed class to such a chain, the physical-time cost, and the identification of the regimes with the depth. The product-form stationary distributions of complex-balanced networks \cite{ACK10} enter the proof of Theorem~E, and the observation that bistability requires free-energy dissipation \cite{GQ09} is consistent with it. Weak reversibility also constrains deterministic steady states: weakly reversible networks admit no nontrivial absolute concentration robustness \cite{PDZ2}. We are not aware of earlier results on how commitment lifetimes in infinite reaction networks scale with the rate of reverse reactions.

\subsection*{Organization}
Section~\ref{sec:setting} sets up the model, the depth and the finite case, and proves a counting lemma for reverse reactions used throughout. Section~\ref{sec:switch} proves Theorem~A. Section~\ref{sec:general} proves Theorems~B and~C. Section~\ref{sec:onecount} develops the trace-chain criteria and proves Theorem~D and the threshold theorem for the driven-cycle family. Section~\ref{sec:balance} proves Theorem~E and its deterministic counterpart. Section~\ref{sec:remarks} lists the exact computations and open problems.
\section{Setting, commitment depth and the finite case}\label{sec:setting}

\subsection{Networks and their completions}
We use the conventions of \cite{PDZ1}. A reaction $r$ has source $s_r\in\N^d$ and target $t_r\in\N^d$, and in a fixed volume it fires from $x\ge s_r$ at rate $\kappa_r\prod_i x_i!/(x_i-(s_r)_i)!$. Let $\cN_0$ be a finite network with rate constants $\kappa_r>0$, and let $\mathcal I$ be the set of its reactions whose reverse reaction is absent from $\cN_0$. For $\eps\in[0,1]$ the \emph{completed network} $\cN_\eps$ consists of $\cN_0$ together with the reverse $t_r\to s_r$ of each $r\in\mathcal I$, with rate constant $\eps\bar\kappa_r$, $\bar\kappa_r>0$ fixed. Its generator on $\N^d$ is
\[
Q_\eps=Q_0+\eps Q_1,
\]
where $Q_0$ is the generator of $\cN_0$ and $Q_1$ collects the added reactions with rate constants $\bar\kappa_r$. We write $q_0(y)$, $q_1(y)$ for the total jump rates of $Q_0$, $Q_1$ at $y$; both are bounded by a polynomial in $|y|=\sum_iy_i$, and all jumps have size at most a constant $J$.

For $\eps>0$ every reaction of $\cN_\eps$ has its reverse, so $\cN_\eps$ is weakly reversible. By \cite[Theorem~1.1]{PDZ1} the chain of $\cN_\eps$ is non-explosive and positive recurrent on each of its communicating classes, and all its communicating classes are closed. We use this only for fixed $\eps>0$; the estimates below that are uniform in $\eps$ are proved directly.

\subsection{Costs, levels and depth}
For distinct states $y,z$ we say that $y\to z$ has \emph{cost} $0$ if $Q_0(y,z)>0$ and cost $1$ if $Q_0(y,z)=0<Q_1(y,z)$. The cost of a path is the sum of the costs of its steps.

Fix a closed communicating class $C$ of $Q_0$, the \emph{committed set}, and let $d_C(y)$ be the least cost of a path from $C$ to $y$ (infinite if there is none). Put $S_j=\{y:d_C(y)\le j\}$.

\begin{lemma}\label{lem:levels}
A cost-$0$ step does not increase $d_C$, and every step increases $d_C$ by at most one. In particular each $S_j$ is closed under $Q_0$.
\end{lemma}

\begin{proof}
Append the step to an optimal path from $C$ to its starting point.
\end{proof}

Fix $k\ge1$ with $S_k\ne S_{k-1}$, put $S=S_{k-1}$ and $T=\inf\{t\ge0:X_t\notin S\}$. We call $k$ the \emph{commitment depth} of the neighbourhood $S$. By Lemma~\ref{lem:levels}, every path from $C$ to $S^c$ contains at least $k$ steps of cost one. The function $d_C$ is computed by a breadth-first search with $0$--$1$ costs. Throughout, $\tau_D$ denotes the hitting time of a set $D$, with $\tau_D=0$ if the chain starts in $D$, and a superscript on $\P$ or $\E$ indicates the value of $\eps$; the superscript $0$ refers to the chain of $Q_0$.

\subsection{Counting reverse reactions}
We realise the chain of $Q_\eps$ from the chain of $Q_0$ by thinning. Run the $Q_0$-chain and, independently, a mark process of intensity $\eps q_1(X_v)$. At the first mark the chain jumps from its current state $y$ to $z$ with probability $Q_1(y,z)/q_1(y)$, and the construction restarts from $z$. Every jump produced by a mark is called a \emph{$Q_1$-jump}. A step of cost one is always a $Q_1$-jump; a $Q_1$-jump may also coincide with a $Q_0$-transition.

\begin{lemma}[Mark counting]\label{lem:marks}
Assume that from every $y\in S\setminus C$ the $Q_0$-chain hits $C$ almost surely. For $i\ge1$ and $y\in S\setminus C$ let $f_i(y)$ be the probability under $\P^\eps_y$ that at least $i$ $Q_1$-jumps occur up to and including time $\tau_C\wedge T$. Put $f_0\equiv1$ and $f_i=0$ on $C\cup S^c$ for $i\ge1$. Then
\begin{equation}\label{eq:marks}
f_i(y)\le\eps\,\E^0_y\int_0^{\tau_C}\sum_{z\ne X_v}Q_1(X_v,z)\,f_{i-1}(z)\,dv .
\end{equation}
\end{lemma}

\begin{proof}
Until the first mark the $Q_\eps$-chain follows the $Q_0$-chain, which stays in $S$ by Lemma~\ref{lem:levels}. If no mark occurs before $\tau_C$, no $Q_1$-jump occurs before $\tau_C\wedge T$. Given the $Q_0$-path, the first mark falls in $[v,v+dv)$ with density $\eps q_1(X_v)\exp(-\eps\int_0^vq_1(X_w)\,dw)\le\eps q_1(X_v)$, and it sends the chain to $z$ with probability $Q_1(X_v,z)/q_1(X_v)$. By the strong Markov property at the mark, the conditional probability of at least $i-1$ further $Q_1$-jumps before $\tau_C\wedge T$ is $f_{i-1}(z)$. For $i=1$ the convention $f_0=1$ counts the first mark itself, including the case in which it leaves $S$; for $i>1$ a mark landing in $C\cup S^c$ ends the count, which the convention $f_{i-1}=0$ records.
\end{proof}

\subsection{The finite case}

\begin{theorem}\label{thm:finite}
Assume that $S$ is finite and that $C$ is the only closed class of $Q_0$ contained in $S$. There are $0<c\le C'<\infty$ and $\eps_0>0$ such that
\[
c\,\eps^{-k}\le\E^\eps_xT\le C'\eps^{-k}\qquad(x\in C,\ 0<\eps<\eps_0).
\]
\end{theorem}

\begin{proof}
Since $S$ is finite and closed under $Q_0$, and $C$ is its only closed class, the $Q_0$-chain started in $S\setminus C$ hits $C$ almost surely and $M=\max_{y\in S\setminus C}\E^0_y\tau_C<\infty$. Let $\bar q=\max_Sq_1$. By \eqref{eq:marks} and induction, $f_i\le(\eps\bar qM)^i$ on $S\setminus C$.

\emph{Lower bound.} The set $C$ is closed under $Q_0$, so the chain leaves $C$ only by a $Q_1$-jump, and it lands in $S_1$. If the excursion that starts with this jump reaches $S^c$ before returning to $C$, its path has at least $k$ steps of cost one, so after the first jump at least $k-1$ further $Q_1$-jumps occur before $\tau_C\wedge T$. For $k=1$ the first jump itself may leave $S$. The expected number of $Q_1$-jumps from $C$ during $[0,t]$ is at most $\eps\bar qt$. By the strong Markov property at these jumps,
\[
\P^\eps_x(T\le t)\le\eps\bar q\,t\,\max_{z\in S}f_{k-1}(z)\le\bar q^{\,k}M^{k-1}\eps^kt .
\]
Taking $t=(2\bar q^{\,k}M^{k-1})^{-1}\eps^{-k}$ gives $\E^\eps_xT\ge t/2$.

\emph{Upper bound.} Fix $y_*$ with $d_C(y_*)=k$ and an optimal path from $C$ to $y_*$; its prefix up to the first state outside $S$ has exactly $k$ steps of cost one. Every $y\in S$ has a $Q_0$-path to $C$, and $C$ is irreducible under $Q_0$. Concatenating gives, for each of the finitely many $y\in S$, a fixed path from $y$ to $S^c$ with at most $k$ steps of cost one. Along a fixed path each step occurs next and within one time unit with probability at least a positive constant for cost-zero steps and at least a constant times $\eps$ for cost-one steps. Hence there are $t_*<\infty$ and $c_*>0$ with $\P^\eps_y(T\le t_*)\ge c_*\eps^k$ for all $y\in S$. At time $t_*$ the chain is either outside $S$ or again in $S$, and the Markov property gives $\P^\eps_y(T>jt_*)\le(1-c_*\eps^k)^j$. Thus $\E^\eps_yT\le t_*/(c_*\eps^k)$.
\end{proof}

\begin{remark}\label{rem:trap}
The uniqueness of $C$ cannot be dropped. In a three-site ratchet whose first intermediate is made closed under $Q_0$, every path from $C$ out of $S$ still uses three reverse steps, but the mean exit time grows like $\eps^{-2}$; exact computation gives the fitted exponent $1.996$, against $2.997$ for the ratchet with the forward step present. The intermediate is a second metastable state whose exit costs fewer reverse steps, as described by the $W$-graphs of Freidlin and Wentzell \cite{FW12}.
\end{remark}
\section{Switches controlling weakly reversible expression}\label{sec:switch}

\subsection{Assumptions and statement}
We write states as $y=(s,u)$ and assume the following.
\begin{enumerate}[label=(S\arabic*),leftmargin=3em]
\item The \emph{switch} $s$ takes values in a finite set $\cS$, and $u\in\N^{d}$ collects the free species. Write $n(u)=\|u\|_\infty$ and $w_j(u)=(1+n(u))^j$.
\item \emph{Switch transitions} change $s$ and leave $u$ unchanged. Their total rate is at most $K_s(1+n(u))^{p_s}$, uniformly in $\eps\in[0,1]$.
\item \emph{Expression transitions} change $u$ and leave $s$ unchanged. There is one finite weakly reversible reaction network $\cR$ on the free species such that in configuration $s$ the label $r:\alpha_r\to\beta_r$ of $\cR$ fires at rate $\kappa_r(s)(u)_{\alpha_r}$, where $(u)_\alpha=\prod_i u_i!/(u_i-\alpha_i)!$, and $0<\underline\kappa\le\kappa_r(s)\le\overline\kappa<\infty$ for all $r$, $s$ and $\eps\in[0,1]$.
\item[(R)] From every state of $S$ there is a $Q_0$-path to $C$.
\end{enumerate}
In (S3) the bounds are required for the full generator $Q_\eps$, including $\eps=0$; thus the expression reactions are those of $\cN_0$ that are already reversible, or whose reverse is present in every configuration with a rate constant bounded below. Switch reactions may be catalysed by free species, as in $G_A+M\to G_I+M$, and their reverses may carry the factor $\eps$. The proof also allows $\kappa_r$ to depend on $u$ and $\eps$, provided the same labels are enabled and the two-sided bounds hold. Let $\Gamma$ be the communicating class of $\cR$ containing the initial free counts. Weak reversibility makes $\Gamma$ closed, and since switch transitions do not change $u$, the joint chain stays in $\cS\times\Gamma$. We write $q_1(y)\le K_1(1+n(u))^{r_1}$.

\begin{theorem}\label{thm:switch}
Assume \textup{(S1)--(S3)} and \textup{(R)}, and let $k\ge1$ with $S_k\ne S_{k-1}$. For every $x\in C$ there are $0<c_x\le C_x<\infty$ such that for all sufficiently small $\eps>0$
\begin{equation}\label{eq:switchmain}
c_x\,\eps^{-k}\le\E^\eps_xT\le C_x\,\eps^{-k}.
\end{equation}
Moreover $\log T/\log(1/\eps)\to k$ in probability, and the constants can be chosen uniformly over a finite set of initial states.
\end{theorem}

The proof has three parts: a tail bound uniform in $\eps$ (Proposition~\ref{prop:U1}), a uniform polynomial return bound (Proposition~\ref{prop:return}), and the counting of reverse reactions (Lemma~\ref{lem:marks}).

\subsection{A tail bound uniform in \texorpdfstring{$\eps$}{epsilon}}

\begin{proposition}\label{prop:U1}
Assume \textup{(S1)--(S3)} and fix $n_0$. There are $c,A>0$, $b<\infty$ and $N_0$ such that for all $\eps\in[0,1]$, all initial states $(s_0,u_0)$ with $u_0\in\Gamma$ and $n(u_0)\le n_0$, all $t\ge0$ and all integers $N\ge N_0$,
\begin{equation}\label{eq:U1}
\P^\eps_{(s_0,u_0)}\Big(\sup_{0\le v\le t}n(U_v)\ge N\Big)\le A\,t\,(1+N)^b\,e^{-cN\log N}.
\end{equation}
In particular the joint chain is non-explosive for every $\eps\in[0,1]$. The constants depend on $\cR$, $\Gamma$, $\underline\kappa$, $\overline\kappa$, $K_s$, $p_s$ and $n_0$, but not on $\eps$.
\end{proposition}

If $\Gamma$ is finite, take $N_0>\max_\Gamma n$. Otherwise the proof follows Sections~3--10 of \cite{PDZ1}, applied to the expression network $\cR$ on $\Gamma$, with the switch carried along as an additional component. We list the places where rates or the Markov property enter and indicate what changes. Section numbers refer to \cite{PDZ1}.

\emph{Step 1: graph-theoretic objects (Sections~3--5).} Directions, usable directions, projected phases, negative loops, descent witnesses and the minimal peak $\psi_a$ are defined from the reaction graph of $\cR$. For a usable direction $a$ with $I=\{i:a_i=0\}$ the level is $L_a(u)=a\cdot u+\psi_a(u_I)$ and the relative order of an enabled label $r$ is $d_r=-a\cdot\alpha_r-\psi_a(u_I)$. These take finitely many values, positive orders raise the level by at most $d_r$, and every decrease of the level is at least some $g_a>0$. The preservation of levels along complete copies (Section~5) uses the return word of an enabled expression edge along its complex copy (Lemma~2.1 of \cite{PDZ1}); by (S3) this word is enabled in every configuration. Switch transitions are the identity on $u$, so they change neither levels nor descent targets nor witnesses.

\emph{Step 2: time change and clocks (Section~6.1).} Multiply all rates out of $(s,u)$, expression and switch, by $R^{\psi_a(u_I)}$; the joint jump chain does not change. On the logarithmic domain $\Omega_{a,R}$ the factor $(u)_{\alpha_r}$ is comparable to $\prod_i(u_i+1)^{\alpha_{ri}}$ with constants depending only on $\alpha_r$, so the time-changed expression rates satisfy
\begin{equation}\label{eq:timechanged-joint}
c_0R^{-d_r-\eta}\le\widehat q_r(s,u)\le C_0R^{-d_r+\eta},
\end{equation}
with $c_0,C_0$ depending on $\cR$, $\underline\kappa$, $\overline\kappa$ and not on $s$ or $\eps$. Each relative order $d'$ receives an independent Poisson clock of rate $\Lambda_{d'}=K_0R^{-d'+\eta}$ with independent marks; for $K_0\ge2C_0|\cR|$, a prescribed enabled label of order $d'$ is selected at a ring with probability at least $(c_0/K_0)R^{-2\eta}$, and a ring is void with probability at least $1/2$. Switch transitions receive one more independent clock of rate $\Lambda_W=K_s(1+R)^{p_s}R^{\sup\psi_a}$ with marks chosen according to the time-changed switch rates. Only the upper bound on switch rates is used.

\emph{Step 3: the sampling lemma (Sections~6.2--6.3).} The induction in the sampling lemma of \cite{PDZ1} uses three facts. First, reachability of a target and the budgets $m_j$ are defined through $u$ alone; they are invariant under switch transitions and void rings, and the uniform word length $B$ comes from Dickson's lemma and the translation invariance of targets, independently of rates and of $s$. Second, the number of order-$j$ rings before an independent observation clock is geometric, and given this number the gaps are independent exponential variables independent of the faster clocks, the switch clock and all marks. Third, the selection probabilities of Step~2 hold in every configuration. The switch clock may ring in any gap; it changes neither $u$ nor the level, and the subsequent selection probabilities still obey the bounds of Step~2. Hence the sampling lemma holds for the joint chain with constants depending only on $\cR$, the direction, the target and $[\underline\kappa,\overline\kappa]$. If some enabled label had rate zero in some configuration, the selection bound and the same-level return could fail; this is why (S3) requires a common enabled graph.

\emph{Step 4: local potentials (Section~7).} Run only the non-positive expression clocks and the switch clock, and stop at the first decrease of level or exit from the domain. The stopping time has mean at most $CR^{b\eta}$. Positive-order clocks pre-empt it with probability at most $CR^{-d'+(b+1)\eta}$, and for fixed $0<\theta<1$ and small $\eta$ the ratio of the weight $R^{\theta L_a}$ at the end of a segment to its value at the start has conditional mean at most $1/2$. Switch transitions continue the current segment. The expected number of jumps in a segment is at most the mean stopping time multiplied by $\Lambda_W+\sum_{d'}\Lambda_{d'}$, a polynomial in $R$. The local potential
\[
U^\eps_{a,R}(s,u)=\E^\eps_{(s,u)}\sum_{j<\sigma_\Omega}R^{\theta L_a(U_j)},
\]
defined on the joint jump chain and set to zero outside the domain, therefore satisfies
\begin{equation}\label{eq:localjoint}
R^{-K_a}R^{\theta a\cdot u}\le U^\eps_{a,R}(s,u)\le R^{K_a}R^{\theta a\cdot u}\quad(u\in\Omega_{a,R}),\qquad(P_\eps-I)U^\eps_{a,R}(s,u)=-R^{\theta L_a(u)}
\end{equation}
in the domain, with $K_a$ independent of $\eps$. Here $P_\eps$ is the transition matrix of the joint jump chain, and the identity is the first-step decomposition of that chain, including switch transitions and actual exit points. On an infinite class every state enables at least one expression label, so the jump rate is positive.

\emph{Step 5: gluing and shell drift (Sections~8--9).} The affine approximation of Section~8 is geometric and applies to $\cR$ unchanged. It yields a finite family $a_\lambda\in[0,1]^d$, offsets $b_\lambda(R)=o(R)$ and $F_R(u)=\max_\lambda\{a_\lambda\cdot(u+\one)+b_\lambda(R)\}$. Take $R=2N$ and the shell $\{\lceil\rho N\rceil\le n(u)<N\}$. Gluing the potentials \eqref{eq:localjoint} as in Section~9 gives $V^\eps_R(s,u)$ with a fixed $K$ such that
\begin{equation}\label{eq:shelljoint}
R^{-K}R^{\theta F_R(u)}\le V^\eps_R(s,u)\le R^{K}R^{\theta F_R(u)},\qquad(P_\eps-I)V^\eps_R(s,u)\le-R^{-K}R^{\theta F_R(u)},
\end{equation}
the first pair on the shell and its one-step neighbourhood, the drift on the shell. The only point at which a jump enters the gluing estimate is the bound $dJ$ on the change of an affine value under one jump; switch transitions do not change $u$ and contribute nothing. In addition,
\begin{equation}\label{eq:Fbounds}
F_R(u)\le d(n(u)+1)+b_*(R),\qquad F_R(u)\ge n(u)/2\quad(\lceil\rho N\rceil-J\le n(u)\le N+J),
\end{equation}
with $b_*(R)=\max_\lambda|b_\lambda(R)|=o(N)$, as in Section~9 of \cite{PDZ1}.

\emph{Step 6: escape from a shell in finite time (Section~10).} Take $\rho<1/(8d)$. On the shell, $V^\eps_R$ is a nonnegative supermartingale for the jump chain, so from an entrance point $z$, which has $n\le\lceil\rho N\rceil+J$,
\begin{equation}\label{eq:shellexit}
\P^\eps_z(\text{the shell is left across its outer boundary})\le\frac{V^\eps_R(z)}{\inf_{N\le n\le N+J}V^\eps_R}\le R^{\theta(d\rho-1/2)N+o(N)}.
\end{equation}
Section~10 of \cite{PDZ1} counts the entrances into the shell through the pointwise visit bound, whose constant depends on the smallest rate constant and hence on $\eps$. We count them in physical time instead. Stopped at the first time $n\ge N$, the expected number of entrances during $[0,t]$ is at most $t\sup_{n(u)<N}q_\eps(s,u)\le At(1+N)^b$, by the compensator of the jump process. A path from $n(u_0)\le n_0$ to $n\ge N$ passes through an entrance, since $N-\lceil\rho N\rceil>J$ for large $N$. The strong Markov property at entrances, \eqref{eq:shellexit} and a union bound give \eqref{eq:U1}. If explosion occurred before a finite time with positive probability, $n(U)$ would exceed every $N$ before that time, which \eqref{eq:U1} excludes. \qed

\begin{remark}
Only upper bounds on switch rates enter the proof, so \eqref{eq:U1} holds uniformly over all switch dynamics satisfying (S2), including time-inhomogeneous ones and the limit $\eps=0$.
\end{remark}

\subsection{Uniform polynomial return}

\begin{proposition}\label{prop:return}
Assume \textup{(S1)--(S3)}. For each $j\ge0$ there are $n_j$, $D_j$, $B_j$ and $C_j'$ such that, with $K_j=\{(s,u):n(u)\le n_j\}$ and for all $\eps\in[0,1]$,
\begin{align}
\E^\eps_y\int_0^{\tau_{K_j}}w_j(U_v)\,dv&\le D_j\,w_{B_j}(u),\label{eq:retK}\\
\E^\eps_y\int_0^tw_j(U_v)\,dv&\le C_j'\big(t+w_{B_j}(u)\big)\qquad(t\ge0).\label{eq:occt}
\end{align}
If in addition \textup{(R)} holds, then for every fixed $x_*\in C$ there are $D,B$ with
\begin{equation}\label{eq:U2}
\E^\eps_y\big(\tau_{\{x_*\}}\wedge T\big)\le D\,w_B(u)\qquad(y=(s,u)\in S,\ \eps\in[0,1]),
\end{equation}
and for every $j$ there are $A_j,a_j$ with
\begin{equation}\label{eq:H2pp}
\E^0_y\int_0^{\tau_C}w_j(U_v)\,dv\le A_j\,w_{a_j}(u)\qquad(y\in S\setminus C).
\end{equation}
\end{proposition}

\begin{proof}
If $\Gamma$ is finite take $K_j$ to be the whole space. Let $\Gamma$ be infinite.

\emph{Expected time in a shell.} By \eqref{eq:shelljoint}, $(P_\eps-I)V^\eps_R\le-R^{-2K}V^\eps_R$ on the shell, and $V^\eps_R\ge1$ there by \eqref{eq:Fbounds}. The concave function $W=\log(1+V^\eps_R)$ satisfies
\[
(P_\eps-I)W\le\frac{(P_\eps-I)V^\eps_R}{1+V^\eps_R}\le-\tfrac12R^{-2K}.
\]
Summing up to the exit index $\sigma$ from the shell, truncated at $h$, discarding $W\ge0$ and letting $h\to\infty$ gives $\E^\eps_z\sigma\le2R^{2K}W(z)\le CR^{2K+1}\log R$. On an infinite class the total rate is at least $\underline\kappa$, so each visit lasts at most $1/\underline\kappa$ on average and the physical-time integral of $w_j$ over a shell visit is at most $C R^{2K+1}\log R\,(1+N)^j$.

\emph{Iteration.} From radius $n=n(u)$ take $N=Ln$ with a fixed integer $L>8d$ and $\rho=1/(2L)$, so the inner radius is $\lceil n/2\rceil$. By \eqref{eq:shellexit}, now using $F_R\le d(n+1)+b_*(R)$ at the starting point, the probability of leaving across the outer boundary is at most $e^{-cn\log n}$. A downward exit lands at radius at most $n/2$, an upward exit at radius at most $Ln+J$. With $H(u)=w_{B_j}(u)$ and $B_j$ large enough that $CR^{2K+1}\log R\,(1+N)^j\le C_jw_{B_j}(u)$,
\[
\frac{\E^\eps H(U_{\mathrm{out}})}{H(u)}\le(3/4)^{B_j}+(L+J+1)^{B_j}e^{-cn\log n}\le\lambda_j<1
\]
for $n\ge n_j$. Let $Y_i$ be the starting point of the $i$-th round, set to a cemetery state with $H=0$ once $K_j$ is reached. Then $\E H(Y_i)\le\lambda_j^iH(u)$, and summing the cost of the rounds gives \eqref{eq:retK}.

\emph{Occupation over a time interval.} The cost until the first entrance into $K_j$ is bounded by \eqref{eq:retK}, the time spent in $K_j$ during $[0,t]$ costs at most $tw_j(n_j)$, and each departure from $K_j$ lands at radius at most $n_j+J$, from which the cost until the next entrance is uniformly bounded. The expected number of departures before $t$ is at most $t\sup_{K_j}q_\eps$. The compensator formula, the strong Markov property and Tonelli's theorem give \eqref{eq:occt}.

\emph{Return to a fixed state.} Enlarge $K_j$ so that it contains $x_*$. Under (R), each $z\in K_j\cap S$ has a $Q_0$-path into $C$ and then within $C$ to $x_*$; all these finitely many paths stay in $S$ by Lemma~\ref{lem:levels}. A prescribed step of rate at least $q_{\min}>0$ from a state of total rate at most $q_{\max}$ is the next step and occurs within one time unit with probability at least $q_{\min}\int_0^1e^{-q_{\max}v}dv$. Cost-zero steps have $q_{\min}$ independent of $\eps$, so there are $t_0$ and $p_0>0$ such that from every $z\in K_j\cap S$ the chain reaches $x_*$ within time $t_0$ with probability at least $p_0$. Run trials: wait until $K_j$ or the target $\{x_*\}\cup S^c$ is reached, then try for a window of length $t_0$, and repeat. By \eqref{eq:retK} and the moment bounds over a fixed time window that follow from \eqref{eq:U1}, the expected cost of a trial together with the subsequent return to $K_j$ is bounded uniformly. Since each trial succeeds with conditional probability at least $p$, the total expected cost to reach the target is at most
\begin{equation}\label{eq:trials}
D_j\,w_{B_j}(u)+D_j'/p .
\end{equation}
With $j=0$ and $p=p_0$ this is \eqref{eq:U2}. For $\eps=0$, target $C$ and any $j$, the same argument gives \eqref{eq:H2pp}.
\end{proof}

Conversely, \eqref{eq:H2pp} with $j=0$ implies (R), so under (S1)--(S3) condition (R) is equivalent to the polynomial return condition used in Section~\ref{sec:general}.

\subsection{Checking (R) and computing the depth on a finite graph}

\begin{proposition}\label{prop:switchgraph}
Assume \textup{(S1)--(S3)}. Form a finite graph on $\cS$ with an edge $s\to s'$ whenever some switch reaction from $s$ to $s'$ has a positive bounded-species factor and its free-species threshold can be met inside $\Gamma$; give the edge cost $0$ if such a reaction belongs to $\cN_0$ and cost $1$ otherwise. Then $C$ and every $S_j$ are unions of fibres $\{s\}\times\Gamma$, and $d_C(s,u)$ equals the $0$--$1$ distance in this graph from the configurations of $C$ to $s$. Condition \textup{(R)} holds if and only if every configuration in $S$ reaches the closed strongly connected component of $C$ along cost-$0$ edges. Whether a threshold $v$ can be met inside $\Gamma$ is decidable: iterate the predecessor map $\uparrow w\mapsto\uparrow[\alpha+(w-\beta)_+]$ over the expression edges $\alpha\to\beta$, keeping finite minimal bases, and test whether a representative of $\Gamma$ lies in the resulting upward-closed set.
\end{proposition}

\begin{proof}
Expression transitions are cost-zero, keep $s$ and connect all of $\Gamma$ in each configuration, so every $d_C$-level set is a union of fibres. Before each switch edge, an expression path brings $u$ to a point enabling it at no cost. Conversely, projecting a joint path onto $\cS$ gives a switch path of no larger cost. This proves the formula for $d_C$ and the criterion for (R). The predecessor iteration produces an increasing sequence of upward-closed sets; if it never stabilised, choosing a new minimal element at each stage would give an infinite sequence in $\N^d$ in which no element dominates an earlier one, contradicting Dickson's lemma.
\end{proof}

\subsection{Proof of Theorem~\ref{thm:switch}}

\emph{Upper bound.} Fix a path from $C$ to $S^c$ with exactly $k$ steps of cost one, stopped at its first state outside $S$. For each $z\in K_0\cap S$, follow the cost-zero path of the previous proof into $C$, move within $C$ to the start of the escape path, and follow it. The finitely many concatenated paths fit into one time window, and by the step-by-step estimate each succeeds with probability at least $c\eps^k$. Using \eqref{eq:trials} with $j=0$, target $S^c$ and $p=c\eps^k$ gives $\E^\eps_yT\le D\,w_{B_0}(u)+C\eps^{-k}$.

\emph{Lower bound.} By \eqref{eq:H2pp} with $j=0$, Lemma~\ref{lem:marks} applies. If $f_{i-1}\le D_{i-1}\eps^{i-1}w_{b_{i-1}}$, the integrand in \eqref{eq:marks} is at most a constant times $\eps^{i-1}w_{b_{i-1}+r_1}(U_v)$, since $q_1\le K_1w_{r_1}$ and jumps are bounded. By \eqref{eq:H2pp}, $f_i(y)\le D_i\eps^iw_{b_i}(u)$ for each fixed $i$. Every excursion from $C$ starts with a $Q_1$-jump, and if it leaves $S$ before returning to $C$ it contains at least $k-1$ further $Q_1$-jumps. By the strong Markov property at these departures and the compensator of the $Q_1$-jumps from $C$,
\begin{equation}\label{eq:lowertail}
\P^\eps_x(T\le t)\le D\eps^k\,\E^\eps_x\int_0^tw_{b+r_1}(U_v)\,dv\le D_x\eps^k(1+t),
\end{equation}
where the last step is \eqref{eq:occt}. With $t=(4D_x)^{-1}\eps^{-k}$ the right side is at most $1/2$ for small $\eps$, so $\E^\eps_xT\ge t/2$.

\emph{Convergence in probability.} For $0<\delta<k$, \eqref{eq:lowertail} with $t=\eps^{-k+\delta}$ gives $\P^\eps_x(T\le\eps^{-k+\delta})\to0$, and Markov's inequality with \eqref{eq:switchmain} gives $\P^\eps_x(T>\eps^{-k-\delta})\le C_x\eps^\delta$. \qed

\subsection{Examples}

\begin{example}[Two-step decision with continued expression]\label{ex:twostep}
Let the switch be one copy of a gene in configurations $G_A$, $G_I$, $G_B$, with $G_A+M\to G_I+M$ and $G_I\to G_B$ at rate constant $1$ and reverses at $\eps$, and let $\varnothing\rightleftarrows M$ with production $\alpha>0$ and degradation $1$ in every configuration. Then (S1)--(S3) and (R) hold, $C=\{G_B\}\times\N$, $S_1=\{G_B,G_I\}\times\N$ and $k=2$. Exact solution of the backward equations gives fitted exponents $1.995$ for $\alpha=2$ and $1.974$ for $\alpha=20$ over $\eps\in[10^{-5},10^{-2}]$, and $\eps^2\alpha\,\E T\to1$, in agreement with the leading-order formula $\E T\approx(\eps^2\E_{\pi_0}M)^{-1}$.
\end{example}

\begin{example}[Pair production without individual degradation]\label{ex:pair}
Keep the switch $G_I\to G_B$ and replace the catalysed step by $G_A+P\to G_I+P$ and $G_A+Q\to G_I+Q$ (rate constant $1$, reverses $\eps$). In every configuration let the expression network be
\[
\varnothing\rightleftarrows P+Q,\qquad P+Q\rightleftarrows2P,\qquad P+Q\rightleftarrows2Q,
\]
with production constant $4$ and all other constants $1$. It is weakly reversible, and the class of the empty state is $\Gamma=\{(p,q):p+q\text{ even}\}$. Theorem~\ref{thm:switch} gives $\E T\asymp\eps^{-2}$. No exponential function $V=e^{\theta(w_Pp+w_Qq)}$ satisfies $Q_0V\le-cV+B$: at $(2n,0)$ and $(0,2n)$, which lie in $\Gamma$, $Q_0V/V$ equals $4(e^{\theta(w_P+w_Q)}-1)+2n(2n-1)(e^{\pm\theta(w_Q-w_P)}-1)$, and one of the two second terms is nonnegative. Neither species has its own clearance, so the graph condition of Proposition~\ref{prop:E} fails as well. Exact computation gives the fitted exponent $1.993$ and $\eps^2(4\tanh4)\E T=1.052,\ 1.005,\ 1.0005,\ 1.00005$ for $\eps=10^{-2},\dots,10^{-5}$.
\end{example}

\begin{example}[Failure of (R)]\label{ex:R}
Take a four-state switch with $J\to B$, $J\to I$ and $A\to I$ at rate $1$ and reverses at $\eps$, and an independent $\varnothing\rightleftarrows M$. Then $C=\{B\}$, $S_1=\{B,J,I\}$ and the least cost from $B$ to $A$ is $2$, but $I$ has no $Q_0$-path to $B$. Killing at $A$, the mean hitting times satisfy $\eps(t_B-t_J)=1$, $2t_J-t_B-t_I=1$ and $\eps(2t_I-t_J)=1$, whence $t_B=2+4/\eps$. The exponent is $1$, not $2$.
\end{example}
\section{Typical and mean lifetimes without a switch structure}\label{sec:general}

In this section $C$ may be infinite and switch reactions may change copy numbers. Write $|y|$ for the total copy number, $w_m(y)=(1+|y|)^m$ and $\sigma_R=\inf\{t\ge0:|X_t|>R\}$. We assume $q_i\le C_iw_{p_i}$ for $i=0,1$ and that jumps have size at most $J$. Consider the following hypotheses.
\begin{enumerate}[label=(W),leftmargin=3em]
\item The reactions of $\cN_0$ that are enabled at some state of $C$ form a weakly reversible network.
\end{enumerate}
\begin{enumerate}[label=(H),leftmargin=3em]
\item For every $m\ge0$ there are $A_m,a_m$ with $\E^0_y\int_0^{\tau_C}w_m(X_v)\,dv\le A_mw_{a_m}(y)$ for $y\in S\setminus C$; in particular the $Q_0$-chain hits $C$ almost surely.
\end{enumerate}
Under (W), the chain of $Q_0$ restricted to $C$ is the chain of the weakly reversible network in (W) on one of its communicating classes.

\subsection{Typical lifetimes}

\begin{theorem}\label{thm:typical}
Assume \textup{(W)} and \textup{(H)}, and let $x\in C$.
\begin{enumerate}[label=\textup{(\alph*)},leftmargin=2.5em]
\item For all $K,\gamma>0$, $\P^\eps_x(\sigma_R\le t\wedge T)\to0$ as $\eps\to0$, where $t=\eps^{-K}$ and $R=\eps^{-\gamma}$.
\item $\P^\eps_x(T\le t)\le C_x\eps^k(1+t)$ for all $t\ge0$; in particular $\E^\eps_xT\ge c_x\eps^{-k}$.
\item For $R=\eps^{-\gamma}$ with $\gamma>0$ small enough, $\E^\eps_x[T\wedge\sigma_R]\le C_x\eps^{-k}$.
\item For all $M,\eta>0$, $\limsup_{\eps\to0}\P^\eps_x(\eps^kT>M)\le C_x/M$ and $\limsup_{\eps\to0}\P^\eps_x(\eps^kT\le\eta)\le C_x\eta$. Hence $\log T/\log(1/\eps)\to k$ in probability.
\end{enumerate}
\end{theorem}

\begin{proof}
Fix $o\in C$.

\emph{Step 1: occupation until $o$.} We show that for every $m$
\begin{equation}\label{eq:Gop}
(\cG w_m)(y):=\E^0_y\int_0^{\tau_{\{o\}}}w_m(X_v)\,dv\le B_mw_{b_m}(y)\qquad(y\in S).
\end{equation}
For $y\in C$ apply Proposition~\ref{prop:return} at $\eps=0$ with a single switch configuration and with the network of (W) as expression network: \eqref{eq:retK} bounds the occupation until a finite set, and the trial argument of that proof, with target $\{o\}$, bounds it until $o$. If $C$ is finite, finite-path trials suffice. For $y\in S\setminus C$, (H) bounds the occupation until $\tau_C$. Counting the jump into $C$ with the compensator,
\[
\E^0_yw_b(X_{\tau_C})\le(1+J)^b\E^0_y\int_0^{\tau_C}q_0(X_v)w_b(X_v)\,dv\le C_b\E^0_y\int_0^{\tau_C}w_{b+p_0}(X_v)\,dv,
\]
which is polynomially bounded by (H); the strong Markov property at $\tau_C$ gives \eqref{eq:Gop}. Let $(\cK f)(y)=\sum_{z\ne y}Q_1(y,z)f(z)$ and $\cM=\cG\cK$. If $f\le Dw_m$ then $\cK f\le Cw_{m+p_1}$, so $\cM$ maps polynomially bounded functions to polynomially bounded functions.

\emph{Step 2: many reverse reactions before returning to $o$.} Let $\zeta=\tau_{\{o\}}\wedge T$ and let $F_\ell(y)$ be the probability that at least $\ell$ $Q_1$-jumps occur up to and including $\zeta$, with $F_0=1$ and $F_\ell=0$ on $\{o\}\cup S^c$ for $\ell\ge1$. As in Lemma~\ref{lem:marks},
\begin{equation}\label{eq:Fell}
F_\ell(y)\le\eps(\cM F_{\ell-1})(y)\le C_\ell\,\eps^\ell\,w_{d_\ell}(y).
\end{equation}

\emph{Step 3: large radii before $\zeta$.} Split the path before $\zeta$ at the $Q_1$-jumps. Each piece starts at a state, follows the $Q_0$-chain until $o$ or the next $Q_1$-jump, and ends at the landing point of that jump. Its reward, the sum of $w_m$ at the starting point, at the landing points of the $Q_0$-jumps and at the landing point of the terminal $Q_1$-jump, has mean at most
\[
H_m(y)=w_m(y)+(1+J)^m\big(\cG[(q_0+q_1)w_m]\big)(y)\le C_mw_{h_m}(y),
\]
uniformly in $\eps\in(0,1]$. The $(j+1)$-st piece requires $j$ earlier $Q_1$-jumps, so its reward has unconditional mean at most $\eps^j(\cM^jH_m)(y)$. If $|X|>R$ is reached before $\zeta$, then either at least $L$ $Q_1$-jumps occur before $\zeta$ or one of the first $L$ pieces has reward at least $(1+R)^m$. Hence
\begin{equation}\label{eq:radius}
\P^\eps_y(\sigma_R\le\zeta)\le C_L\eps^Lw_{d_L}(y)+C_{m,L}(1+R)^{-m}w_{d_{m,L}}(y).
\end{equation}
No control of the re-entrance distribution into $C$ is needed: the polynomial bounds of Step~1 hold from every starting point.

\emph{Step 4: a time window.} From $x$, go until $\zeta$, then split the path at departures from $o$. The landing points of these departures lie in a fixed finite set, the expected number of departures before $t\wedge T$ is at most $t\sup_\eps q_\eps(o)$, and \eqref{eq:radius} applies to each piece, so
\[
\P^\eps_x(\sigma_R\le t\wedge T)\le C_{x,m,L}(1+t)\big((1+R)^{-m}+\eps^L\big).
\]
For $t=\eps^{-K}$ and $R=\eps^{-\gamma}$, choosing $L>K$ and $m\gamma>K$ proves (a).

\emph{Step 5: lower tail.} An excursion from $o$ that leaves $S$ before returning to $o$ contains at least $k$ steps of cost one, all $Q_1$-jumps. If it starts with a $Q_0$-jump, it needs $k$ further $Q_1$-jumps, which by \eqref{eq:Fell} has probability $O(\eps^k)$; if it starts with a $Q_1$-jump, which happens at rate $\eps q_1(o)$, it needs $k-1$ further ones, with probability $O(\eps^{k-1})$. The case $x\ne o$ before the first visit to $o$ is covered by \eqref{eq:Fell} with $\ell=k$. Integrating the departure rates over $[0,t]$ gives (b).

\emph{Step 6: truncated mean.} Let $\xi_R=\tau_{\{o\}}\wedge T\wedge\sigma_R$. A $Q_0$-piece started in $S\cap\{|y|\le R\}$ has mean length at most $B(1+R)^b$ by \eqref{eq:Gop}, and a $Q_1$-jump occurs in it with probability at most $C\eps(1+R)^{b+p_1}$. For $R=\eps^{-\gamma}$ with $\gamma<1/(1+b+p_1)$ this probability is at most $1/2$ for small $\eps$, so the number of pieces is dominated by a geometric variable and $\E^\eps_y\xi_R\le2B(1+R)^b$. More precisely,
\[
\E^\eps_y\xi_R\le\cG1(y)+2B\eps\,\cG q_1(y)\,(1+R)^b,
\]
which is bounded uniformly over any fixed finite set of starting points. Now fix a path from $o$ to $S^c$ with exactly $k$ steps of cost one; it exists because $S_k\ne S_{k-1}$ and $C$ is irreducible under $Q_0$, and we may take its suffix after the last visit to $o$. A cycle from $o$ consists of the holding time at $o$ and the time until the next visit to $o$, or until $T\wedge\sigma_R$. It follows the fixed path with probability at least $c\eps^k/q_\eps(o)$, and its mean length is at most $1/q_\eps(o)+C$. Summing over cycles gives (c).

\emph{Step 7.} The first claim of (d) follows from (a) with $t=M\eps^{-k}$ and Markov's inequality applied to $T\wedge\sigma_R$ using (c); the second is (b) with $t=\eta\eps^{-k}$.
\end{proof}

\subsection{Mean lifetimes under a Lyapunov condition}

\begin{enumerate}[label=(L),leftmargin=3em]
\item There are a function $V\ge0$ on $S$ of at most polynomial growth, extended by $V=0$ on $S^c$, a finite set $K\subset S$ and $B<\infty$ such that $Q_0V(y)\le-1$ and $Q_1V(y)\le B(-Q_0V(y))$ for all $y\in S\setminus K$.
\end{enumerate}

\begin{theorem}\label{thm:lyapunov}
Assume \textup{(L)} and that from every state of $S$ there is a $Q_0$-path to $C$. Then for every $x\in C$ there is $C_x$ with $\E^\eps_xT\le C_x\eps^{-k}$ for all small $\eps>0$. If moreover \textup{(W)} and \textup{(H)} hold, then $\E^\eps_xT\asymp\eps^{-k}$.
\end{theorem}

\begin{proof}
For $\eps\le1/(2B)$ and $y\in S\setminus K$, $Q_\eps V=Q_0V+\eps Q_1V\le(1-\eps B)Q_0V\le-1/2$. Jumps of $Q_0$ stay in $S$, and jumps of $Q_1$ into $S^c$ only lower $Q_1V$ since $V=0$ there. Stop at $\tau_K\wedge T$, at the exit from a large box and at a fixed time, apply Dynkin's formula, and let the box and the time increase; the chain of $Q_\eps$ is non-explosive for fixed $\eps>0$ \cite{PDZ1}. Monotone convergence gives $\E^\eps_y(\tau_K\wedge T)\le2V(y)$.

Fix $o\in C$ and enlarge $K$ to contain it. From each point of $K$ choose a $Q_0$-path to $o$; these finitely many paths stay in $S$. A trial follows the chosen path and ends at the first step that differs from it. The success probability and the mean duration of a trial are bounded uniformly in small $\eps$, and a failed trial ends in a fixed finite set, from which the mean time to return to $K$ or to leave $S$ is at most $2\max V$ over that set. Summing a geometric series gives $\E^\eps_y(\tau_{\{o\}}\wedge T)\le2V(y)+C$.

A cycle from $o$ consists of the holding time at $o$, of mean $1/q_\eps(o)$, and the time until the next visit to $o$ or $T$, whose mean is bounded since the first jump lands in a fixed finite set. Along a fixed path from $o$ to $S^c$ with $k$ steps of cost one, the cycle succeeds with probability at least $c\eps^k/q_\eps(o)$, and $q_\eps(o)$ is bounded. Summing over cycles gives $\E^\eps_oT\le(1+Cq_\eps(o))/(c\eps^k)$, and the passage from $x$ to $o$ is bounded as above. The two-sided statement follows with Theorem~\ref{thm:typical}(b).
\end{proof}

\subsection{An exponential Lyapunov condition and a graph criterion}
Let $U$ be the set of species that are unbounded on the class under consideration; the other species take finitely many values. For $w\in(0,\infty)^U$ and $\theta>0$ put $V(y)=e^{\theta w\cdot y_U}$ and, for a reaction $r$, $\delta_r=w\cdot(\Delta_r)_U$.
\begin{enumerate}[label=(G),leftmargin=3em]
\item There are $w$, $\theta>0$, $c>0$, $B<\infty$ and $\eps_0>0$ such that $Q_\eps V\le-cV+B$ for all $\eps\in[0,\eps_0]$.
\end{enumerate}
The following condition is read off the reaction table of $\cN_\eps$, the added reverse reactions included.
\begin{enumerate}[label=(E\arabic*),leftmargin=3em]
\item Every reaction with $\delta_r>0$ has at most one unbounded species among its reactants.
\item For each $i\in U$ let $g_i(m)$ be the sum, over reactions whose unbounded reactants are $q_r\ge0$ copies of $X_i$ and nothing else, of $\kappa_r\,\phi_r\,(m)_{q_r}(e^{\theta\delta_r}-1)$, where $\phi_r$ is the maximum over the bounded species of their mass-action factor if $\delta_r>0$ and the minimum if $\delta_r<0$, added reverse reactions with $\delta_r>0$ are counted with rate constant $\eps_0\bar\kappa_r$, and those with $\delta_r<0$ are omitted. Then $g_i$ is a polynomial with negative leading coefficient.
\end{enumerate}
In words, every unbounded species has a clearance of its own that dominates its own amplification at high copy number, and no reaction that increases copy numbers needs two unbounded species to meet.

\begin{proposition}\label{prop:E}
Condition \textup{(E1)--(E2)} implies \textup{(G)} and \textup{(L)}. If in addition $C$ is the only closed class of $Q_0$ meeting $S$, then $\E^0_y\tau_C\le A(1+|y|)$ for $y\in S$, and every state of $S$ has a $Q_0$-path to $C$.
\end{proposition}

\begin{proof}
We have $Q_\eps V=F_\eps V$ with $F_\eps(y)=\sum_r\lambda_r(y)(e^{\theta\delta_r}-1)$. Reactions with $\delta_r=0$ contribute zero and reactions with $\delta_r<0$ contribute at most zero; those whose unbounded reactants are not powers of a single species are dropped, and the others are bounded above using the minimum of the bounded factor. Reactions with $\delta_r>0$ have, by (E1), either no unbounded reactant, contributing a bounded amount, or $q_r$ copies of one $X_i$, bounded using the maximum of the bounded factor and $\eps\le\eps_0$. Hence $F_\eps(y)\le C_0+\sum_{i\in U}g_i(y_i)$ for all $\eps\in[0,\eps_0]$. Each $g_i$ is bounded above and tends to $-\infty$, so there is $M$ with $F_\eps\le-1$ when $\max_iy_i\ge M$; on the remaining finite set $F_\eps$ is bounded. This gives (G) with $c=1$.

For (L), let $V_1=w\cdot y_U$ on $S$ and $V_1=0$ on $S^c$. Since $e^{\theta\delta}-1\ge\theta\delta$, the same bookkeeping gives $\theta\big(Q_0V_1+\eps_0Q_1^+V_1\big)\le C_0+\sum_ig_i(y_i)$, where $Q_1^+$ keeps only the added reactions with $\delta_r>0$; the right side tends to $-\infty$ as $\max_iy_i\to\infty$. Hence $Q_0V_1\le-1$ outside a finite set and $Q_1V_1\le Q_1^+V_1\le(C-Q_0V_1)/\eps_0\le B(-Q_0V_1)$ there; setting $V_1=0$ on $S^c$ only lowers $Q_1V_1$.

For the last claim, the bound $Q_0V_1\le-1$ outside a finite set $K'$ and $Q_0V_1\le C$ everywhere give $\E^0_y\tau_{K'}\le V_1(y)+C$ by Dynkin's formula. The $Q_0$-chain stays in $S$ and returns to the finite set $K'\cap S$ infinitely often, so some state there is recurrent and belongs to a closed class, which must be $C$. Hence every state of $K'\cap S$ has a $Q_0$-path to $C$, which gives $t_0$ and $p_0>0$ for reaching $C$ within time $t_0$ from $K'\cap S$; after a failure the expected value of $V_1$ has increased by at most $Ct_0$. Geometric trials give $\E^0_y\tau_C\le A(1+|y|)$.
\end{proof}

Under (G) alone we obtain the logarithmic law without hypothesis (W).

\begin{theorem}\label{thm:G}
Assume \textup{(G)}, that $C$ is irreducible under $Q_0$, and that $\E^0_y\tau_C\le A(1+|y|)^a$ for $y\in S\setminus C$. Then $\E^\eps_xT\le C_x\eps^{-k}$, $\P^\eps_x(T\le\eps^{-k+\delta})\to0$ for every $\delta>0$, and $\log T/\log(1/\eps)\to k$ in probability.
\end{theorem}

\begin{proof}
\emph{Upper bound.} Let $K_0=\{V\le2B/c\}$, a finite set since $V$ is exponential in the unbounded coordinates. Outside $K_0$, $Q_\eps V\le-B$, so $\E^\eps_y\tau_{K_0}\le V(y)/B$. From each point of the finite set $K_0\cap S$ the chain reaches $C$ and then a fixed $x_*\in C$ within a fixed time with probability at least $p_0/2$ for small $\eps$, and then follows a fixed escape path with $k$ steps of cost one within time $t_*$ with probability at least $c_1\eps^k$. After a failed attempt the position $Y$ satisfies $\E V(Y)\le\max_{K_0}V+B(t_0+t_*)$ by Dynkin's formula. Summing over attempts gives $\E^\eps_xT\le V(x)/B+C\eps^{-k}$.

\emph{Lower bound.} Take $\gamma>0$ small, $R=\eps^{-\gamma}$, $D_R=\{|y|\le R\}$ and $t=\eps^{-k+\delta}$. Since $V(X_s)+B(t-s)$ is a supermartingale on $[0,t]$, the maximal inequality gives $\P(\sup_{s\le t}|X_s|>R)\le(V(x)+Bt)e^{-\theta w_{\min}R}$, which is smaller than every power of $\eps$. Inside $D_R$, $q_1\le K_1(1+R)^{r_1}=:\bar q_R$. Split an excursion from $C$ into $Q_0$-pieces ending at the next $Q_1$-jump; each piece lasts on average at most $A(1+R)^a$ before reaching $C$, so it contains a $Q_1$-jump with probability at most $\eps\bar q_RA(1+R)^a\le1/2$ for small $\gamma$. Hence the probability of a further $Q_1$-jump before returning to $C$ is at most $p=2\eps\bar q_RA(1+R)^a$, and an excursion that leaves $S$ within $D_R$ has probability at most $p^{k-1}$. The expected number of excursions from $C\cap D_R$ in $[0,t]$ is at most $\eps\bar q_Rt$. Thus
\[
\P^\eps_x(T\le t,\ \sup_{s\le t}|X_s|\le R)\le C\,t\,\eps^k(1+R)^{kr_1+(k-1)a}=C\eps^{\delta-\gamma(kr_1+(k-1)a)},
\]
which tends to zero for $\gamma<\delta/(kr_1+(k-1)a)$. The statement in probability follows with Markov's inequality.
\end{proof}

\begin{remark}
Proposition~\ref{prop:E} and an exact check of the drift on large boxes show that (E) holds for the infinite committed class of Example~\ref{ex:twostep}, for a Keizer-type clearance state, for a two-step prion reappearance model, for a toggle switch with reversible binding and expression, for cooperative positive autoregulation $G+2P\rightleftarrows GP_2$, for a Schl\"ogl-type committed dynamics in which cubic clearance dominates quadratic amplification, and for a linear cascade $G\to R\to P$. It fails for Lotka--Volterra interactions, for the antithetic integral controller, and for clearance by sequestration alone, $\varnothing\to A$, $\varnothing\to B$, $A+B\to\varnothing$. Example~\ref{ex:pair} is covered by Theorem~\ref{thm:switch} but not by (E).
\end{remark}

\subsection{Mean and typical lifetimes can separate}

The state consists of one switch molecule in configuration $A$, $B$, $D$ or $E$ and $n$ copies of $X$; write $A_n$ and so on. All rate constants of $\cN_0$ equal $1$, and the added reverse reactions have the coefficients listed.
\begin{center}
\begin{tabular}{lll}
\toprule
reactions of $\cN_0$ & constants & added reverse reactions \\
\midrule
$B\rightleftarrows B+X$ & $1$, $1$ & none \\
$A\to B$,\quad $A+2X\to B+2X$ & $1$ each & $100\eps$ each \\
$A\to D+X$,\quad $A+2X\to D+3X$ & $1$ each & $\eps$ each \\
$D\to B$,\quad $D+2X\to B+2X$ & $1$ each & $\eps$ each \\
$E\to A$,\quad $E+X\to B+X$ & $1$ each & $\eps$ each \\
\bottomrule
\end{tabular}
\end{center}

\begin{theorem}\label{thm:ustar}
For this network, $C=\{B_n:n\ge0\}$, $k=2$ and $T=\tau_{\{E_0\}}$. Hypotheses \textup{(W)} and \textup{(H)} hold, so the conclusions of Theorem~\ref{thm:typical} hold; in particular $\eps^2T$ is tight and bounded away from zero in probability. Nevertheless, for every fixed $x\in C$,
\begin{equation}\label{eq:ustar}
\liminf_{\eps\downarrow0}\eps\log\E^\eps_xT\ge\log5-1>0 .
\end{equation}
\end{theorem}

\begin{proof}
The reactions active in $C$ are $B\rightleftarrows B+X$, so (W) holds. From $A$, $D$ or $E$ the $Q_0$-chain reaches $C$ in at most three jumps, each of rate at least one, while $n$ grows by at most one, so $\E^0_y\int_0^{\tau_C}(1+|X_v|)^mdv\le3(3+n)^m$ and (H) holds. One reverse step leads from $B_n$ to $A_n$, $D_n$ and, for $n\ge1$, to $E_n$. The only edge into $E_0$ is the reverse step $A_0\to E_0$, so $S_1$ is the whole class except $E_0$, $k=2$ and $T=\tau_{\{E_0\}}$.

\emph{Trace chain.} Write $f_n=1+n(n-1)$, $m=n+1$, $a=f_n$, $g=f_m$ and $h=\eps ma$. For $n\ge1$ the states $A_n$, $D_m$, $E_n$ lie between $B_n$ and $B_m$: from $A_n$ the chain jumps to $B_n$ and $D_m$ at rate $a$ each and to $E_n$ at rate $\eps$; from $D_m$ to $B_m$ at rate $g$ and to $A_n$ at rate $h$; from $E_n$ to $A_n$ at rate $1$ and to $B_n$ at rate $n$. Let $p_A,p_D,p_E$ be the probabilities of reaching $B_m$ before $B_n$. The first-step equations $(2a+\eps)p_A=ap_D+\eps p_E$, $(g+h)p_D=g+hp_A$, $mp_E=p_A$ have, with $\ell=a+\eps n/m$ and $\mathcal D=ag+\ell(g+h)$, the solution
\begin{equation}\label{eq:ustarblock}
p_A=ag/\mathcal D,\qquad1-p_D=h\ell/\mathcal D,\qquad p_E=p_A/m.
\end{equation}
Counting only the time spent in $B$-states and deleting excursions that return to the same $B$-state, the sequence of visited $B$-levels is a birth--death chain with
\begin{equation}\label{eq:ustarrates}
\lambda_n=1+\eps\Big(100a+\frac nm\Big)p_A,\qquad\mu_{n+1}=m+\eps g(1-p_D),
\end{equation}
and physical time is at least the time spent in $B$-states.

\emph{Bounds.} Let $N=\lfloor1/\eps\rfloor$ and $1\le n\le N-1$. Since $h/g\le\eps m\le1$ and $\ell\le2a$, we have $p_A\ge1/5$. From $D_m$, reaching $B_n$ first requires the jump to $A_n$, so $1-p_D\le h/g$. Hence $\mu_{n+1}\le m+\eps^2ma\le2m$ and, using $f_n\ge n(n+1)/2$,
\begin{equation}\label{eq:ustarratio}
\frac{\lambda_n}{\mu_{n+1}}\ge\frac{100\,\eps f_n}{10\,(n+1)}\ge5\eps n .
\end{equation}

\emph{Lower bound.} From $B_n$ with $n\ge2$ the chain must visit $B_1$ before $E_0$, because $A_0$ is entered only from $B_0$ and $D_1$, and these only from $B_0$, $B_1$. Reflect the trace chain at $N$ and kill it at $1$; by a monotone coupling this gives a lower bound for the original time from $B_2$ to $B_1$. For the reflected chain, the mean time $t_i$ to reach $1$ satisfies $\Delta_N=1/\mu_N$, $\Delta_i=(1+\lambda_i\Delta_{i+1})/\mu_i$ for $\Delta_i=t_i-t_{i-1}$, whence
\[
t_2\ge\frac1{\mu_2}\prod_{n=2}^{N-1}\frac{\lambda_n}{\mu_{n+1}}\ge\frac{(5\eps)^{N-2}(N-1)!}{\mu_2}.
\]
Since $1/(N+1)<\eps\le1/N$, the logarithm of the right side is $N(\log5-1)+O(\log N)$. From any fixed $x\in C$ the chain reaches $B_2$ before $E_0$ along a fixed path in $C$ with probability bounded below, and \eqref{eq:ustar} follows.
\end{proof}

The separation comes from the region where $n$ is of order $1/\eps$. There, one reverse step on the branch through $A$ and $D$ raises $n$ by one, while lowering it along the same branch takes two reverse steps, and the switch reaction $A\to D+X$ changes the copy number, which (S2) forbids. Condition (L) fails as well: for any polynomial $V$ the ratio $Q_1V/(-Q_0V)$ is unbounded, which also follows from \eqref{eq:ustar} and Theorem~\ref{thm:lyapunov}. The network is the member $\beta=1$ of the family studied in Section~\ref{sec:lockin}.
\section{Polynomial versus exponential lifetimes for one unbounded copy number}\label{sec:onecount}

\subsection{Chain-block structure and the exact trace chain}

\begin{definition}\label{def:chainblock}
We say that $S$ has a \emph{chain-block structure} with bottom index $n_0$ if the following holds. There are observed states $b_n$, $n\ge n_0$, finite blocks $I_n$, $n\ge n_0$, and a finite bottom set $K$, such that:
\begin{enumerate}[label=(\roman*),leftmargin=2.5em]
\item the states of $S$ are those of $K$, the $b_n$ with $n>n_0$ and the states of the blocks; one unbounded species has copy number $n$ up to a fixed bounded offset on $b_n$ and on $I_n$, the other species take finitely many values, and $|I_n|$ is bounded;
\item from $I_n$ the chain jumps only within $I_n$ or to $b_n$, $b_{n+1}$; direct jumps between observed states join only neighbours; from the tail $\{b_n:n>n_0\}\cup\bigcup_nI_n$ the chain enters $K\cup S^c$ only at $b_{n_0}$, which lies either in $K$ or in $S^c$;
\item consecutive observed states are joined through $I_n$ or directly, and every state of a block can reach an endpoint inside the block.
\end{enumerate}
\end{definition}

This holds when the other species form a finite set of switch configurations and the reactions have a fixed template beyond some level; the examples below are of this kind. Fix $\eps>0$. In a block $I_n$ let $p^+_z$ and $p^-_z$ be the probabilities that the chain started at $z\in I_n$ reaches $b_{n+1}$, respectively $b_n$, first, and let $m_z$ be the mean physical time to reach one of them. These solve finite linear systems with unique solutions, by (iii). Writing $q$ for jump rates, put
\begin{align}
\lambda_n&=q(b_n,b_{n+1})+\sum_{z\in I_n}q(b_n,z)\,p^+_z,\qquad
\mu_n=q(b_n,b_{n-1})+\sum_{z\in I_{n-1}}q(b_n,z)\,p^-_z,\label{eq:tracerates}\\
g_n&=1+\sum_{z\in I_{n-1}\cup I_n}q(b_n,z)\,m_z .\label{eq:tracecost}
\end{align}

\begin{lemma}\label{lem:trace}
Delete the time spent outside observed states and the excursions from an observed state that return to it. The resulting process $Y$ on $\{n\ge n_0\}$ is a birth--death chain with rates $\lambda_n,\mu_n$, and the expected physical time spent by the original chain until $b_{n_0}$ is reached equals $\E\int_0^{\tau_{n_0}}g_{Y_s}\,ds$, computed for $Y$. Let $\rho_i=\mu_i/\lambda_i$, $R_n=\lambda_n/\mu_{n+1}$, $W_{n_0+1}=1$ and $W_m=\prod_{n=n_0+1}^{m-1}R_n$. For integers $n_0\le a<i<H$,
\begin{equation}\label{eq:hit}
\P_i(\tau_H<\tau_a)=\frac{\sum_{j=a}^{i-1}\prod_{v=a+1}^j\rho_v}{\sum_{j=a}^{H-1}\prod_{v=a+1}^j\rho_v},
\end{equation}
and
\begin{equation}\label{eq:meanphys}
\E_{b_i}\tau^{\phys}_{b_{n_0}}=\sum_{j=n_0+1}^i\frac1{\mu_jW_j}\sum_{m\ge j}g_mW_m .
\end{equation}
\end{lemma}

\begin{proof}
Each departure from $b_n$ is labelled up, down or return according to which observed state is reached next. Exponential holding times and the strong Markov property make these independent renewal trials; keeping only the time at $b_n$ and the up and down labels yields the rates \eqref{eq:tracerates}. A trial from $b_n$ has mean physical duration $g_n/q(b_n)$, by \eqref{eq:tracecost}, and ends the stay at $b_n$ with probability $(\lambda_n+\mu_n)/q(b_n)$, so the mean physical time from $b_n$ to the next distinct observed state is $g_n/(\lambda_n+\mu_n)$. The strong Markov property at successive observed stays gives the cost representation; no independence between durations and directions is needed. Formula \eqref{eq:hit} is the classical harmonic-function formula. For \eqref{eq:meanphys}, reflect $Y$ at $N\ge i$, write $t_j$ for the mean cost to reach $n_0$ and $\Delta_j=t_j-t_{j-1}$; then $\mu_j\Delta_j=g_j+\lambda_j\Delta_{j+1}$ and $\Delta_N=g_N/\mu_N$. Multiplying by $W_j$ and summing backwards gives \eqref{eq:meanphys} truncated at $N$. Reflection deletes the time spent above $N$, and the deleted cost increases to the full cost as $N\to\infty$, so monotone convergence gives \eqref{eq:meanphys}.
\end{proof}

We assume polynomial bounds: there is $p$ with
\begin{equation}\label{eq:polyrates}
1\le g_n\le C\eps^{-p}(1+n)^p,\qquad c\eps^p(1+n)^{-p}\le\lambda_n,\mu_n\le C\eps^{-p}(1+n)^p .
\end{equation}
These hold when all enabled rates lie between $c\eps^p$ and $C\eps^{-p}(1+n)^p$, since each block is left through a path of bounded length. A killing rate in the trace chain, as in Section~\ref{sec:lockin}, only decreases the probability of reaching the upper endpoint first. Finally, \eqref{eq:tracerates}--\eqref{eq:tracecost} are rational functions of the rates, so for rational or algebraic rate constants the inequalities used below can be certified by quantifier elimination after substituting $\eps=t^q$; in our examples we verify them directly.

\subsection{Two criteria}

\begin{theorem}[Exponential criterion]\label{thm:G1}
Assume a chain-block structure with \eqref{eq:polyrates}, and let $x$ be a fixed state from which $b_{n_0+1}$ is reached within $S$ with probability at least $c\eps^{p}$. Let $0<L_0<H_0<U_0<V_0$ and $\gamma>0$, and let $L,H,U,V$ be the integer parts of these constants times $\eps^{-\gamma}$. Suppose there are $q\in(0,1)$, $i_0$ and $C_0$ such that for small $\eps$
\begin{equation}\label{eq:barrier}
\rho_i\le q\ (L<i<H),\qquad\rho_i\ge q^{-1}\ (U<i<V),\qquad\rho_i\le1+C_0\eps^\gamma\ (i_0\le i<H).
\end{equation}
Then $\P_x(\tau_{b_H}<T)\ge c_x\eps^{p_x}$, and for $H\le i\le U$ and $t\ge0$
\begin{equation}\label{eq:trapexit}
\P_{b_i}\big(\tau^{\phys}_{\{b_L,b_V\}}\le t\big)\le t\big(\mu_Hq^{H-L-1}+\lambda_Uq^{V-U-1}\big)\le Ct\eps^{-P}e^{-c\eps^{-\gamma}} .
\end{equation}
The high-copy region $\{b_L,\dots,b_V\}\cup I_L\cup\dots\cup I_{V-1}$ lies in $S$, and $\E_xT\ge\exp(c'\eps^{-\gamma})$ for some $c'>0$.
\end{theorem}

\begin{proof}
In \eqref{eq:hit} from $n_0+1$ the numerator is $1$. In the denominator each product over a fixed initial range costs at most a power of $\eps$, and the remaining factors multiply to at most $\exp(C_0\eps^\gamma H)$, bounded; there are $H-n_0$ terms. So $b_H$ is reached from $b_{n_0+1}$ before $b_{n_0}$ with probability at least a power of $\eps$. Each time $Y$ jumps down from $H$, \eqref{eq:hit} bounds the probability of reaching $L$ before $H$ from $H-1$ by $\prod_{i=L+1}^{H-1}\rho_i\le q^{H-L-1}$; similarly, from $U+1$ the probability of reaching $V$ before $U$ is at most $q^{V-U-1}$. In trace time $t$ the expected numbers of such jumps are at most $\mu_Ht$ and $\lambda_Ut$, and physical time exceeds trace time; this gives \eqref{eq:trapexit} with $c=\frac12\log(1/q)\min(H_0-L_0,V_0-U_0)$. Any path leaving the high-copy region passes through $b_L$ or $b_V$. Taking $t=\exp(\frac12c\eps^{-\gamma})$ and combining with the entrance probability gives the bound on $\E_xT$.
\end{proof}

\begin{theorem}[Polynomial criterion]\label{thm:G2}
Assume a chain-block structure with \eqref{eq:polyrates}. Suppose $R_n\le r<1$ for all $n\ge N(\eps)$, where $N(\eps)\le C\eps^{-p}$, and let $M_\eps=\max_{m>n_0}W_m$. Let $x$ be a fixed state of $S$ from which $b_{n_0+1}$ is reached within $S$ with probability at least $c\eps^p$, and assume that every state of $K$ has a fixed path to $S^c$. Then
\begin{equation}\label{eq:maxweight}
c_x\eps^{p_x}M_\eps\le\E_xT\le C_x\eps^{-P_x}M_\eps .
\end{equation}
In particular, in this class the mean lifetime is polynomial in $1/\eps$ if and only if $M_\eps$ is. This holds if
\begin{equation}\label{eq:logbias}
R_n\le1+\frac A{1+n}\qquad\text{from a fixed index up to }N(\eps).
\end{equation}
\end{theorem}

\begin{proof}
Since $g_m\ge1$, \eqref{eq:meanphys} from $b_{n_0+1}$ is at least $M_\eps/\mu_{n_0+1}$, and $T$ is at least the time to reach $b_{n_0}$. For the upper bound, the terms with $m\le N$ are bounded by $M_\eps$ and \eqref{eq:polyrates}, and the tail satisfies $W_{N+j}\le M_\eps r^j$ with $\sum_jr^j(1+N+j)^p\le(1+N)^p\sum_jr^j(1+j)^p$. The outer factors $1/(\mu_jW_j)$ for a fixed starting level are at most powers of $1/\eps$. If $b_{n_0}\in K$, run trials along fixed paths from the states of $K$ to $S^c$; a failed trial ends in a fixed finite set, from which the return to $K$ or to $S^c$ costs at most $C\eps^{-P}M_\eps$, and each trial succeeds with probability at least $c\eps^p$. Under \eqref{eq:logbias} the product $W_m$ is at most a power of $\eps$ times $(1+N)^A$.
\end{proof}

The same arguments give bounds for typical times. Let $J\le C\eps^{-p}$ and $\sigma_J$ the hitting time of $b_J$. Reflecting below $J$ instead of using the full sum,
\begin{equation}\label{eq:typup}
\P_x(T>t)\le\P_x(\sigma_J<T)+\frac{C_x\eps^{-P_x}}t\max_{n_0<m<J}W_m ,
\end{equation}
and under the hypotheses of Theorem~\ref{thm:G1}, with $p_\eps=\P_x(\sigma_H<T)$,
\begin{equation}\label{eq:typlow}
\P_x(T\le t)\le1-p_\eps+Ct\eps^{-P}e^{-c\eps^{-\gamma}} .
\end{equation}
Exact first-passage formulas for birth--death chains are classical \cite{DSS05}; the additional steps here are the elimination of blocks from a reaction table, the physical-time cost and the verification of the exit structure.

\subsection{A complete dichotomy for a two-state switch}

Consider one switch molecule in state $A$ or $B$ and a species $X$, with the reactions below; all coefficients are fixed and positive.
\begin{center}
\begin{tabular}{lll}
\toprule
reaction & forward constant & reverse constant\\
\midrule
$B\to A$ & $s$ & $\eps\bar s$\\
$B\to B+X$ & $a_0$ & $\eps d_0$\\
$B+X\to B+2X$ & $a$ & $c$ (present in $\cN_0$)\\
$B+2X\to B+3X$ & $b$ & $\eps d$\\
\bottomrule
\end{tabular}
\end{center}
Start from $A_1$, which is a closed class of $Q_0$ with one point. One reverse step leads to $B_1$, from which $Q_0$ moves among $\{A_n,B_n:n\ge1\}$; reaching $B_0$ requires the further reverse step $B_1\to B_0$. Thus $k=2$, $S=\{A_n,B_n:n\ge1\}$ and $T=\tau_{B_0}$. With observed states $b_n=B_n$, bottom index $0$, and $A_n$ a one-point block attached to $B_n$, the trace rates in $B$-time are
\begin{equation}\label{eq:twostaterates}
\lambda_n=a_0+an+bn(n-1),\qquad\mu_n=\eps d_0n+cn(n-1)+\eps dn(n-1)(n-2).
\end{equation}
Each visit to $A$ inserts a holding time of mean $1/(\eps\bar s)$ and returns to the same $B_n$, and visits to $A$ occur at rate $s$ in $B$-time. Hence \eqref{eq:meanphys} becomes
\begin{equation}\label{eq:twostatemean}
\E_{A_1}T=\frac1{\eps\bar s}+\Big(1+\frac s{\eps\bar s}\Big)\frac1{\eps d_0}\sum_{m\ge1}W_m,\qquad W_1=1 .
\end{equation}

\begin{theorem}\label{thm:dichotomy}
Let $\nu=a/c-2$. For every choice of the fixed positive coefficients:
\begin{enumerate}[label=\textup{(\roman*)},leftmargin=2.5em]
\item if $b<c$, then $\E_{A_1}T=\Theta(\eps^{-2})$;
\item if $b=c$ and $a<c$, then $\E_{A_1}T=\Theta(\eps^{-2})$; if $b=c$ and $a=c$, then $\E_{A_1}T=\Theta(\eps^{-2}\log(1/\eps))$; if $b=c$ and $a>c$, then $\E_{A_1}T=\Theta(\eps^{-2-(\nu+1)/2})$;
\item if $b>c$, then
\begin{equation}\label{eq:rateI}
\lim_{\eps\downarrow0}\eps\log\E_{A_1}T=I:=\int_0^{z_*}\log\frac b{c+dz}\,dz=\frac{b-c-c\log(b/c)}d>0,\qquad z_*=\frac{b-c}d,
\end{equation}
$\eps\log T\to I$ in probability, and the chain reaches $B_n$ with $n\ge H_0/\eps$, for any fixed $H_0<z_*$, before $T$ with probability at least $1-C\eps$.
\end{enumerate}
In all cases $\P_{A_1}(T\le t)\le(\bar sd_0/s)\eps^2t$.
\end{theorem}

\begin{proof}
\emph{Rate expansion.} From \eqref{eq:twostaterates},
\begin{equation}\label{eq:Rexp}
R_n=\frac{b+(a-b)/n+a_0/n^2}{(1+1/n)\{c+\eps d(n-1)+\eps d_0/n\}}=\frac b{c+\eps dn}\big(1+O(n^{-1})\big),
\end{equation}
uniformly in $0<\eps\le1$, because $\eps d/(c+\eps dn)\le1/n$. For fixed small $n$, $R_n$ is bounded above and below uniformly in $\eps\in[0,1]$. With $K_1=a_0+a+b$ and $N=\max(2,\lceil4K_1/(\eps d)\rceil)$ we have $\lambda_n\le K_1n^2$ and $\mu_{n+1}\ge\eps dn^3/2$ for $n\ge N$, so $R_n\le1/2$ there.

\emph{Lower tail.} The expected number of entrances from $A$ into $B$ during $[0,t]$ is at most $\eps\bar st$. During a stay in $B$ the exit rate is at most $\eps d_0$ (only from $B_1$), while the independent clock returning to $A$ has rate $s$, so the stay ends with an exit with probability at most $\eps d_0/s$. Summing over entrances gives the last claim.

\emph{(i).} Setting $\eps=0$ in \eqref{eq:Rexp} only increases $R_n$, and $R^0_n\to b/c<1$. Hence $W_m$ decays geometrically from a fixed index, $\sum W_m=\Theta(1)$, and \eqref{eq:twostatemean} gives $\Theta(\eps^{-2})$.

\emph{(ii).} If $b=c$ then $R^0_n=1+\nu/n+O(n^{-2})$, so $W^0_m\asymp m^\nu$. Moreover $R^0_n/R_n=1+\eps(d(n-1)+d_0/n)/c$. For $m\le\lfloor1/\eps\rfloor$ the increments $\eps(d(n-1)+d_0/n)/c$ are bounded, and $u/(1+K)\le\log(1+u)\le u$ for $0\le u\le K$, so
\[
C_1m^\nu e^{-C_2\eps m^2}\le W_m\le C_3m^\nu e^{-C_4\eps m^2}\qquad(m\le\lfloor1/\eps\rfloor).
\]
Beyond $\lfloor1/\eps\rfloor$, \eqref{eq:Rexp} gives ratios uniformly below one, so that part of the sum is exponentially small. For $m\le\eps^{-1/2}$ the exponential factors are bounded above and below, and on dyadic blocks $m\in[2^j\eps^{-1/2},2^{j+1}\eps^{-1/2})$ they decay like $e^{-C_44^j}$. Hence $\sum_mW_m$ is $\Theta(1)$, $\Theta(\log(1/\eps))$ or $\Theta(\eps^{-(\nu+1)/2})$ according as $\nu<-1$, $\nu=-1$ or $\nu>-1$, that is $a<c$, $a=c$ or $a>c$. Substitute into \eqref{eq:twostatemean}.

\emph{(iii), mean.} For $0\le z\le Z$ and $m=\max(1,\lfloor z/\eps\rfloor)$, summing the logarithm of \eqref{eq:Rexp} gives $\log W_m=\sum_{n<m}\log\frac b{c+\eps dn}+O(\log(1/\eps))$, so $\eps\log W_m\to F(z)=\int_0^z\log\frac b{c+du}\,du$ uniformly on compacts. The function $F$ has the unique maximiser $z_*$ and maximum $I$. Taking $Z$ beyond both $z_*$ and the threshold $\eps N$ and using $\sum_{m\le N}W_m\le(N+1)M_\eps$ together with the geometric tail gives \eqref{eq:rateI}. The closed form of $I$ follows by integration.

\emph{(iii), entrance and typical time.} By \eqref{eq:twostaterates}, $\rho_n=\frac{c+\eps dn}b(1+O(1/n))$ uniformly for $n\ge2$, while $\rho_1=\eps d_0/(a_0+a)$. Choose $0<L_0<H_0<z_*<U_0<V_0$; there are $i_0$ and $q<1$ with $\rho_n\le q$ for $i_0\le n<H$ and $\rho_n\ge1/q$ for $U<n<V$. By \eqref{eq:hit}, $1-\P_{B_1}(\tau_{B_H}<\tau_{B_0})\le C\eps$, and the initial wait in $A_1$ does not change this. Given $0<\eta<I$, take $H_0<z_*$ so close to $z_*$ that $F(H_0)>I-\eta/2$. After a jump from $H$ to $H-1$, the probability of reaching $0$ before $H$ is at most $\prod_{i=1}^{H-1}\rho_i=\mu_1/(\mu_HW_H)$, so $\P_{B_H}(T\le t)\le t\mu_1/W_H$. With $t=\exp((I-\eta)/\eps)$ this tends to zero, and adding the entrance failure $C\eps$ gives $\P_{A_1}(T\le t)\to0$. For $t=\exp((I+\eta)/\eps)$, Markov's inequality and \eqref{eq:rateI} give $\P_{A_1}(T>t)\to0$.
\end{proof}

With all other coefficients equal to $1$, the value $b=1/2$ falls under (i), $b=1$ gives the logarithmic correction, and $b=2$ gives $I=1-\log2$. The reaction graph is the same in all three cases, so no criterion based on the unweighted graph alone can separate the regimes. Case (ii) with $a>c$ shows that the lifetime can be polynomial with an exponent different from the depth. Birth--death processes with weak competition display related subcritical, critical and supercritical regimes, with the same kind of logarithmic integral \cite{SS13}; here quadratic production competes with quadratic clearance and with a cubic slow reverse step, and the statement concerns a fixed committed state, the depth and physical time.

\subsection{A driven cycle with an expression strength}\label{sec:lockin}

We add an expression strength $\beta\ge1$ to the network of Theorem~\ref{thm:ustar}: $B\to B+X$ now has rate constant $\beta$, and $B+X\to B$ keeps rate constant $1$. Let $f(n)=1+n(n-1)$. The transitions of the full chain are
\begin{center}
\begin{tabular}{llll}
\toprule
transition & rate & transition & rate\\
\midrule
$B_n\to B_{n+1}$ & $\beta$ & $B_n\to B_{n-1}$ & $n$\\
$B_n\to A_n$ & $100\eps f(n)$ & $A_n\to B_n$ & $f(n)$\\
$A_n\to D_{n+1}$ & $f(n)$ & $D_{n+1}\to A_n$ & $\eps(n+1)f(n)$\\
$B_n\to D_n$ & $\eps f(n)$ & $D_n\to B_n$ & $f(n)$\\
$A_n\to E_n$ & $\eps$ & $E_n\to A_n$ & $1$\\
$B_n\to E_n$ & $\eps n$ & $E_n\to B_n$ & $n$\\
\bottomrule
\end{tabular}
\end{center}
The committed class consists of the states $B_n$, the depth is $2$ and $T=\tau_{E_0}$, as in Theorem~\ref{thm:ustar}. The observed states are $b_n=B_n$, with bottom set $K=\{B_0,B_1,A_0,D_0,D_1\}$ and blocks $I_n=\{A_n,D_{n+1},E_n\}$ for $n\ge1$. With $m=n+1$, $a_n=f(n)$, $g=f(m)$, $h=\eps ma_n$, $\ell=a_n+\eps n/m$ and $\mathcal D=a_ng+\ell(g+h)$, the block probabilities are $p_A=a_ng/\mathcal D$, $1-p_D=h\ell/\mathcal D$ and $p_E=p_A/m$, and
\begin{equation}\label{eq:lockrates}
\lambda_n=\beta+\eps\Big(100f(n)+\frac n{n+1}\Big)p_A,\qquad\mu_{n+1}=n+1+\eps f(n+1)(1-p_D).
\end{equation}
At the bottom, $A_0$ and $D_1$ are entrance states with exits $B_0$, $B_1$, $E_0$. With $D_0^*=2+2\eps+\eps^2$, the trace chain on $\{0,1,\dots\}$ in $B$-time has
\begin{equation}\label{eq:lockbottom}
\lambda_0=\beta+\frac{100\eps}{D_0^*},\quad\mu_1=1+\frac{\eps^2}{D_0^*},\quad\kappa_0=\frac{100\eps^2(1+\eps)}{D_0^*},\quad\kappa_1=\frac{\eps^3}{D_0^*},
\end{equation}
where $\kappa_0,\kappa_1$ are killing rates (exit to $E_0$) and $\kappa_i=0$ for $i\ge2$. Let $N=\lfloor1/\eps\rfloor$. For $1\le n<N$,
\begin{equation}\label{eq:lockbounds}
\tfrac15\le p_A\le\tfrac12,\qquad n+1\le\mu_{n+1}\le2(n+1),\qquad\beta+10\eps n(n+1)\le\lambda_n\le\beta+51\eps n^2 .
\end{equation}
Indeed $a_n\le\ell\le2a_n$ and $h\le g$ give $2a_ng\le\mathcal D\le5a_ng$; $1-p_D\le h/g$ gives $\eps g(1-p_D)\le\eps^2ma_n\le m$; and $n(n+1)/2\le f(n)\le n^2$.

\begin{theorem}\label{thm:lockin}
Let $\sigma_N$ be the hitting time of $B_N$.
\begin{enumerate}[label=\textup{(\alph*)},leftmargin=2.5em]
\item \emph{Persistence of the trap.} For $\eps\le1/10$, every $n\ge N$ and $t\ge0$, $\P_{B_n}(T\le t)\le16t\eps^{-1}2^{-0.6/\eps}$.
\item \emph{Threshold for reaching the trap.} Let $\beta=\theta/\eps$ with $\theta>0$ fixed, and put
\[
r_\theta(z)=\frac{z(2+z+z^2)}{\theta(2+z)+100z^2},\qquad F_\theta(z)=\int_0^z\log r_\theta(u)\,du\quad(0\le z\le1),
\]
$\theta_*=\sup\{\theta>0:F_\theta(z)>0\text{ for some }0<z\le1\}$. Then $0.0026<\theta_*<0.0027$, and
\[
\eps\log\P_{B_2}(\sigma_N<T)\to-\max_{0\le z\le1}F_\theta(z)<0\quad(\theta<\theta_*),\qquad\P_{B_2}(T<\sigma_N)=O_\theta(\eps^5)\quad(\theta>\theta_*).
\]
\item \emph{A finite-$\eps$ bound.} If $\eps\le1/10$ and $\beta\ge1.6/\eps+4$, then $\P_{B_2}(T<\sigma_N)\le8/\beta$.
\item \emph{Weak expression.} If $\beta\ge1$ and $\eps\beta\le1/8000$, then with $J=\lfloor1/(204\eps)\rfloor$, $\P_{B_2}(\sigma_J<T)\le C\eps^{-4}e^{-0.0027/\eps}$.
\item \emph{Typical lifetime.} If $\beta=\theta/\eps$ with $\theta>0$ fixed, then $\eps\log T$ is bounded away from $0$ and $\infty$ in probability, for $\theta<\theta_*$ as well as for $\theta>\theta_*$. If $\beta=1$, then $\eps^2T$ is tight and bounded away from zero in probability.
\item \emph{Driven cycle.} The cycle $B_n\to A_n\to D_{n+1}\to B_{n+1}\to B_n$ has ratio of forward to backward rate products $100/(\beta\eps)$, so the chain is not reversible unless $\beta\eps=100$.
\end{enumerate}
\end{theorem}

\begin{proof}
\emph{(a).} Let $L=\lceil2/(5\eps)\rceil$. For $L<i<N$, \eqref{eq:lockbounds} gives $\lambda_i\ge4(i+1)$ and $\mu_i\le2i$, so $\rho_i\le1/2$; also $\mu_N\le2N$. Exit requires the trace chain to reach level $1$, hence to cross from $N$ down to $L$. Counting downward jumps from $N$ as in the proof of Theorem~\ref{thm:G1} gives $\P_{B_N}(T\le t)\le2Nt\,2^{-(N-1-L)}\le16t\eps^{-1}2^{-0.6/\eps}$, and starting above $N$ only adds a passage through $N$.

\emph{(b).} With $v_0=1$, $\Delta_0=0$, $\mu_0=0$, the recursion $\Delta_{i+1}=(\mu_i\Delta_i+\kappa_iv_i)/\lambda_i$, $v_{i+1}=v_i+\Delta_{i+1}$ solves the killed first-step equations, and since $\kappa_i=0$ for $i\ge2$,
\begin{equation}\label{eq:lockhit}
\P_{B_2}(\sigma_N<T)=\Big(1+\frac{\Delta_2}{v_2}\sum_{j=2}^{N-1}\prod_{i=2}^j\rho_i\Big)^{-1}.
\end{equation}
For $\eps i=z\in[\delta,1]$, \eqref{eq:lockrates} gives $p_A(i)\to1/(2+z)$ and $1-p_D(i-1)\to z/(2+z)$ uniformly, so $\rho_i\to r_\theta(z)$ uniformly. By \eqref{eq:lockbounds}, $c_\theta\eps i\le\rho_i\le C_\theta\eps i$ for $2\le i<N$, so the low range contributes $O_\theta(\delta(1+|\log\delta|))$ to $\eps\sum\log\rho_i$. Riemann sums and $\delta\downarrow0$ give $\eps\log\prod_{i=2}^j\rho_i=F_\theta(\eps j)+o(1)$ uniformly in $2\le j<N$.

For each $z>0$, $F_\theta(z)$ is continuous and strictly decreasing in $\theta$. As $\theta\downarrow0$ the integrand tends to $\log[(2+z+z^2)/(100z)]$, positive for small $z>0$, and monotone convergence applies, so the set in the definition of $\theta_*$ is nonempty. On the other hand $r_\theta(z)>1$ is equivalent to $\theta<D(z)=z(2-99z+z^2)/(2+z)$, and where $D$ is positive it is at most $z-49z^2\le1/196$; so $\theta_*\le1/196$. For $\theta>\theta_*$, $F_\theta<0$ on $(0,1]$, with a strictly negative maximum on $[\delta,1]$ for every $\delta>0$. By \eqref{eq:lockbottom} and the recursion, $\Delta_1=\Theta_\theta(\eps^3)$, $\Delta_2=\Theta_\theta(\eps^4)$ and $v_2\to1$. For $\theta<\theta_*$ the largest term of the sum in \eqref{eq:lockhit} is $\exp((\max F_\theta+o(1))/\eps)$ and there are $O(1/\eps)$ terms, which gives the first limit. For $\theta>\theta_*$ take $0<\delta\le\min(\theta/4,1/2)$; for $2\le i\le\delta/\eps$, $\rho_i\le2\eps i/\theta\le1/2$ and $\rho_2=O_\theta(\eps)$, so this part of the sum is $O_\theta(\eps)$, while the rest is at most $C\eps^{-1}e^{-c_\theta/\eps}$; multiplying by $\Delta_2/v_2$ gives $O_\theta(\eps^5)$.

The bounds on $\theta_*$ are certified in exact arithmetic. The numerator of $D'(z)$ is $4-396z-93z^2+2z^3$, strictly decreasing on $[0,1]$ with a sign change, so whenever $\{D>\theta\}$ is nonempty $\log r_\theta$ is negative, then positive, then negative, and $\max F_\theta$ is attained at $0$ or at the upper crossing. The crossing is enclosed by rational bisection; $\int_0^z\log u\,du=z(\log z-1)$ is computed directly, and the logarithms of the two remaining increasing polynomial factors are bounded by left and right Riemann sums on $1024$ intervals, with logarithms evaluated by the series $\log u=2\sum_{j\ge0}t^{2j+1}/(2j+1)$, $t=(u-1)/(u+1)$, after reduction to $[1,2]$ and with an explicit tail bound. This gives $F_{13/5000}(z)\ge1.14\times10^{-4}$ at a witness $z$, and $F_{27/10000}\le-1.75\times10^{-4}$ at the upper crossing.

\emph{(c).} If $i+1\le\beta/4$ then $\lambda_i\ge\beta\ge4(i+1)$; otherwise $i>2/(5\eps)$ and \eqref{eq:lockbounds} gives the same bound. Hence $\rho_i\le1/2$ for $2\le i<N$ and $\rho_2\le4/\beta$, and \eqref{eq:hit} between $1$ and $N$ gives $\P_{B_2}(T<\sigma_N)\le8/\beta$.

\emph{(d).} Let $j_1=\lceil4\beta\rceil$. By \eqref{eq:lockbounds}, $\lambda_i\le2\beta$ for $i\le j_1$, since $51\eps(4\beta+1)^2\le1275\eps\beta^2\le\beta$, and $\rho_i\ge2$ for $j_1\le i\le J$, since $i\ge4\beta$ and $102\eps i\le1/2$. Hence $\prod_{i=2}^{J-1}\rho_i\ge(j_1!/(2\beta)^{j_1})2^{J-1-j_1}\ge e^{-j_1}2^{J-1}$. Replacing $N$ by $J$ in \eqref{eq:lockhit} and using $\Delta_2\ge\kappa_1/\lambda_1\ge c\eps^4$, $v_2\le C$ and $j_1\le1/(1600\eps)$ gives the claim, since $0.0027<(\log2)/204-1/1600$.

\emph{(e).} Let $H=\min(\lfloor\beta/4\rfloor,\lfloor1/(2\eps)\rfloor)$ and $L'=\lfloor H/2\rfloor$. For $2\le i\le H$, $\rho_i\le2i/\beta\le1/2$ and $\rho_2\le4/\beta$, so $\P_{B_2}(T<\sigma_H)\le8/\beta$, and counting downward jumps from $H$ gives
\begin{equation}\label{eq:lowtrap}
\P_{B_2}(T\le t)\le8/\beta+2Ht\,2^{-(H-L'-1)} .
\end{equation}
For $\beta=\theta/\eps$, $H\asymp1/\eps$, so $T\ge2^{c/\eps}$ with probability tending to one. For the upper bound, \eqref{eq:lockrates} and $p_A\le g/h$ give $\lambda_n\le\beta+101(n+1)$, and $1-p_D\ge h/(2g+h)$ with $h/g\ge\eps n/3$ for $n\ge2$ gives $\mu_{n+1}\ge\eps(n+1)^2/4$ for $n\ge6/\eps$. If $\beta\le B/\eps$, then $R_n\le1/2$ for $n\ge\max(1000,B+1)/\eps$, and $R_n\le101+B/(\eps(n+1))$ before; the positive parts of $\log R_n$ sum to $O(1/\eps)$. Theorem~\ref{thm:G2} gives $\E_{B_2}T\le\exp(C_B/\eps)$, and Markov's inequality gives the upper bound in probability. For $\beta=1$, the network is that of Theorem~\ref{thm:ustar}.

\emph{(f).} The forward product is $100\eps f(n)\cdot f(n)\cdot f(n+1)\cdot(n+1)$ and the backward product is $\beta\cdot\eps f(n+1)\cdot\eps(n+1)f(n)\cdot f(n)$; Kolmogorov's criterion \cite{Kel79} gives the last statement.
\end{proof}

Parts (b) and (e) separate two thresholds. The constant $\theta_*$ governs whether the chain reaches $1/\eps$ copies of $X$ before leaving. The lifetime is exponential in $1/\eps$ for every $\beta$ proportional to $1/\eps$, because expression itself is then of order $1/\eps$, and \eqref{eq:lowtrap} shows that it is already stretched-exponential for $\beta=\eps^{-1/2}$. For $\beta=O(\log(1/\eps))$, \eqref{eq:typup} with $J$ as in (d) and the bound $W_m\le e^{2\beta}$ below $J$ gives a polynomial upper bound for typical times. For $\eps=10^{-4}$, exact computation gives $\P_{B_2}(\sigma_N<T)$ equal to $4.5753350\times10^{-6}$, $0.99745743$ and at least $0.99999999$ for $\beta=20,25,30$.
\section{Detailed balance}\label{sec:balance}

Write the reactions of the completed network in reversible pairs $y_r\rightleftarrows y'_r$ with rate constants $\kappa^+_r(\eps)$ and $\kappa^-_r(\eps)$. Reactions that are already reversible in $\cN_0$ have constants independent of $\eps$.

\begin{theorem}\label{thm:balance}
Assume $c\eps^p\le\kappa^\pm_r(\eps)\le C\eps^{-p}$ for all pairs, and that for each small $\eps>0$ there is $c_\eps\in(0,M]^d$, with $M$ independent of $\eps$, such that
\begin{equation}\label{eq:db}
\kappa^+_r(\eps)\,c_\eps^{\,y_r}=\kappa^-_r(\eps)\,c_\eps^{\,y'_r}\qquad\text{for every pair }r .
\end{equation}
Let $x$ be a fixed state and let $D$ be a set of states that can be reached from $x$ along a fixed finite path. Then $\E^\eps_x\tau_D\le C_x\eps^{-P_x}$ for small $\eps$. In particular this applies to $D=S^c$, so the mean lifetime is at most polynomial in $1/\eps$. No assumption on the number of unbounded species is needed.
\end{theorem}

\begin{proof}
Let $\Gamma$ be the communicating class of $x$ in $\cN_\eps$; it does not depend on $\eps>0$. Multiplying \eqref{eq:db} by the falling factorials, the reaction and its reverse share the remainder vector, so with $w_\eps(y)=c_\eps^{\,y}/y!$ we have $w_\eps(y)q(y,z)=w_\eps(z)q(z,y)$ for every pair of states. Since $\sum_yw_\eps(y)<\infty$ and the chain is non-explosive, the normalisation $\pi_\eps$ of $w_\eps$ on $\Gamma$ is its stationary distribution; this product form is the one of \cite{ACK10}.

Let $\mathcal M$ be the set of minimal elements of $\Gamma$ in the coordinatewise order. By Dickson's lemma $\mathcal M$ is finite, and every $y\in\Gamma$ dominates some $u\in\mathcal M$. Using $(u+z)!\ge z!$,
\begin{equation}\label{eq:dickson}
\frac{\sum_{y\in\Gamma}c_\eps^{\,y}/y!}{c_\eps^{\,x}/x!}\le x!\,e^{dM}\sum_{u\in\mathcal M}c_\eps^{\,u-x}.
\end{equation}
Along a fixed reaction path from $x$ to $u$ inside $\Gamma$, \eqref{eq:db} expresses $c_\eps^{\,u-x}$ as a product of ratios $\kappa^\pm_r/\kappa^\mp_r$, each at most $C\eps^{-2p}/c$. Hence $\pi_\eps(x)\ge c\eps^{p'}$, even if some activities tend to zero quickly.

Use $x$ as a renewal point. By the return-time formula for positive recurrent chains \cite{Nor97}, a cycle from $x$ to the next return has mean length $1/(\pi_\eps(x)q_\eps(x))$. Along the fixed path, the probability that a cycle reaches $D$ before returning to $x$ is at least $c\eps^{p''}$, and a successful cycle may be stopped at $\tau_D$. By Wald's identity, $\E^\eps_x\tau_D\le1/(\pi_\eps(x)q_\eps(x)c\eps^{p''})$, and $q_\eps(x)\ge c\eps^p$.
\end{proof}

\begin{proposition}\label{prop:feasible}
Let the columns of $\mathsf D$ be the net changes $y'_r-y_r$ of the pairs, and write $\log(\kappa^+_r/\kappa^-_r)=\xi_r+\sigma_r\log\eps$. Activities $c_\eps\in(0,M]^d$ satisfying \eqref{eq:db} for all small $\eps$ exist if and only if
\begin{equation}\label{eq:feasible}
\mathsf D^\top b=\xi\quad\text{and}\quad\mathsf D^\top\alpha=\sigma\ \text{for some }b\in\R^d,\ \alpha\in[0,\infty)^d .
\end{equation}
\end{proposition}

\begin{proof}
If \eqref{eq:feasible} holds, take $c_{\eps,i}=e^{b_i}\eps^{\alpha_i}$, which is bounded for $\eps\le1$. Conversely, \eqref{eq:db} reads $\mathsf D^\top\log c_\eps=\xi+\sigma\log\eps$. With $t=-\log\eps$ and $v_t=(\log M\,\one-\log c_\eps)/t\ge0$ we get $\mathsf D^\top v_t=\sigma+O(1/t)$. The cone $\mathsf D^\top[0,\infty)^d$ is finitely generated and hence closed, so $\sigma$ lies in it. Then $\xi\in\operatorname{im}\mathsf D^\top$ as well.
\end{proof}

The first condition in \eqref{eq:feasible} is the Wegscheider condition on a basis of $\ker\mathsf D$; the second is a linear feasibility problem. Activities with nonnegative exponents correspond to the irreversible limits considered by Gorban, Mirkes and Yablonsky \cite{GMY13}, in which equilibrium concentrations tend to zero while the forward constants stay fixed.

\begin{example}\label{ex:divergent}
Take $B\to A$ and $B\to B+X$ with forward constants $1$ and reverse constants $\eps$. From $A_1$ the chain needs $A_1\to B_1$ and then $B_1\to B_0$, so $k=2$ and $T=\tau_{B_0}$. The activities $c_A=1$, $c_B=\eps$, $c_X=1/\eps$ satisfy \eqref{eq:db}, but $c_X$ is not bounded. The $B$-trace chain has $\lambda_n=1$ and $\mu_n=\eps n$, so $W_m=\eps^{-(m-1)}/m!$, and \eqref{eq:twostatemean} gives
\begin{equation}\label{eq:divergent}
\E_{A_1}T=\frac1\eps+\Big(1+\frac1\eps\Big)\big(e^{1/\eps}-1\big).
\end{equation}
The network is detailed balanced, and its lifetime is exponential because the equilibrium abundance of $X$ diverges: the only clearance of $X$ is the slow reverse reaction. If the forward birth constant is allowed to depend on $\eps$ as $\beta=\eps(\log(1/\eps))^2$, the factor $e^{1/\eps}-1$ becomes $(e^{\beta/\eps}-1)/\beta$ and $\log\E_{A_1}T\sim(\log(1/\eps))^2$, an intermediate growth rate.
\end{example}

\subsection{Deterministic steady states}

\begin{proposition}\label{prop:det}
Under \eqref{eq:db} with $c_\eps\in(0,M]^d$, the positive steady states of the deterministic mass-action system of $\cN_\eps$ in a fixed stoichiometric compatibility class $y_0+\operatorname{im}\mathsf D$ stay bounded as $\eps\to0$.
\end{proposition}

\begin{proof}
Along the deterministic system the relative entropy $\sum_i[y_i\log(y_i/c_{\eps,i})-y_i+c_{\eps,i}]$ has derivative $-\sum_r(J^+_r-J^-_r)\log(J^+_r/J^-_r)\le0$, where $J^\pm_r$ are the mass-action fluxes; this follows from \eqref{eq:db}. At a positive steady state every pair is balanced, so $\log(y/c_\eps)\perp\operatorname{im}\mathsf D$. Suppose steady states $y_j$ in the fixed class diverge, possibly along a sequence $\eps_j\to0$. Passing to a subsequence, $y_j/\|y_j\|\to v\ne0$ with $v\ge0$ and $v\in\operatorname{im}\mathsf D$. For each $i$ with $v_i>0$ we have $y_{j,i}\to\infty$ while $c_{\eps_j,i}\le M$, so $v\cdot\log(y_j/c_{\eps_j})>0$ eventually, a contradiction.
\end{proof}

For the two-state switch of Theorem~\ref{thm:dichotomy} the deterministic switch fraction in $B$ is $\eps\bar s/(s+\eps\bar s)$, and $\dot x=[B]P_\eps(x)$ with
\[
P_\eps(x)=a_0+(a-\eps d_0)x+(b-c)x^2-\eps dx^3 .
\]
For small $\eps$, $P_\eps(x)/x^2$ is strictly decreasing on $(0,\infty)$ from $+\infty$ to a negative value, so there is a unique positive root, and it is locally asymptotically stable within the class of fixed switch total. As $\eps\to0$ the root converges to the positive root of $a_0+ax+(b-c)x^2$ if $b<c$, behaves like $\sqrt{a/(d\eps)}$ if $b=c$, and like $(b-c)/(d\eps)$ if $b>c$. In the critical case $b=c$ the deterministic steady state escapes to infinity while the stochastic mean lifetime stays polynomial, so the escape of a deterministic steady state does not by itself imply an exponential lifetime.
\section{Exact computations and open problems}\label{sec:remarks}

\subsection{Exact computations}
All numerical statements in this paper come from exact or certified computations on the full chains, not from simulation. Means and hitting probabilities of finite truncations were computed in rational arithmetic, or by cancellation-free recursions with outward rounding, and compared with the trace-chain formulas of Lemma~\ref{lem:trace}; truncation errors were bounded analytically or by monotonicity of reflection. Table~\ref{tab:exact} lists representative values.

\begin{table}[ht]
\caption{Representative exact computations.}\label{tab:exact}
\begin{tabular}{ll}
\toprule
statement & value\\
\midrule
Example~\ref{ex:pair}, $\eps=10^{-5}$ & $\eps^2(4\tanh4)\,\E T=1.00005$\\
Example~\ref{ex:R} & $\E_BT=2+4/\eps$ exactly\\
Theorem~\ref{thm:ustar}, $\eps=1/128$, reflected at $128$ & $\E_{B_2}\tau_{B_1}\ge1.4568417\times10^{141}$\\
Theorem~\ref{thm:dichotomy}, $b=1/2$, $\eps=1/128$ & $\eps^2\E_{A_1}T\in[3.4619549,3.4619550]$\\
Theorem~\ref{thm:dichotomy}, $b=2$, $\eps=1/128$ & $\E_{A_1}T\in[1.1704556,1.1704557]\times10^{20}$\\
Theorem~\ref{thm:dichotomy}, $b=2$, $\eps=1/16384$ & $\eps\log\E_{A_1}T=0.3076$, against $I=1-\log2=0.3069$\\
Theorem~\ref{thm:dichotomy}, $b=c$, $a=2$, $\eps\approx1.5\times10^{-5}$ & local exponent $2.506$, against $2.5$\\
Example~\ref{ex:divergent}, $\eps=1/64$ & $\E_{A_1}T\in[4.0528469,4.0528470]\times10^{29}$\\
Theorem~\ref{thm:lockin}(c), $\eps=1/64$, $\beta=132$ & $\P_{B_2}(T<\sigma_N)\in[1.0757744,1.0757745]\times10^{-8}$\\
Theorem~\ref{thm:lockin}(d), $\eps=1/8192$, $\beta=1$ & $\P_{B_2}(\sigma_N<T)\le1.7619434\times10^{-21}$\\
\bottomrule
\end{tabular}
\end{table}

For Theorem~\ref{thm:dichotomy}, formula \eqref{eq:twostatemean} was also checked against an independent solution of the backward equations of the full chain on $\{A_n,B_n\}$, with relative differences below $10^{-10}$. The trace-chain formulas for the networks of Theorems~\ref{thm:ustar} and~\ref{thm:lockin} agree digit by digit with direct solution of the full chain, including the intermediate configurations, on small truncations. The scripts are available from the authors.

\subsection{Open problems}
\begin{enumerate}[leftmargin=2em]
\item \emph{Several unbounded copy numbers.} Section~\ref{sec:onecount} treats chains reducible to one unbounded coordinate. A classification of polynomial and exponential lifetimes for several unbounded species is open.
\item \emph{General weakly reversible committed dynamics.} Theorem~\ref{thm:typical} gives typical lifetimes under (W) and (H), and Theorem~\ref{thm:ustar} shows that the mean can be exponential. A structural condition, weaker than (S1)--(S3) and (L), that guarantees a mean of order $\eps^{-k}$ is not known. Switch reactions that bind free species reversibly, such as $G+P\rightleftarrows GP$, can be reduced to (S2) in total-count coordinates when the free pool stays large, but we do not pursue this here.
\item \emph{Irreversible expression.} If the expression network is itself not weakly reversible, as in the antithetic integral controller with irreversible pairwise annihilation, neither Theorem~\ref{thm:switch} nor Theorem~\ref{thm:typical} applies, and even the lower bound $\E T\gtrsim\eps^{-k}$ is open.
\item \emph{Critical window.} The behaviour of the driven-cycle family for $\beta\eps$ in a shrinking window around $\theta_*$ requires finer estimates.
\item \emph{Formal verification.} The proof of \cite[Theorem~1.1]{PDZ1}, on which Section~\ref{sec:switch} builds, has been checked in Lean~4 \cite{PDZ1}. The modifications made here, and the results of Sections~\ref{sec:general}--\ref{sec:balance}, have not been formalised.
\end{enumerate}

\subsection*{Statement on the use of AI tools}
In accordance with arXiv's policy on generative AI tools, we report that large language models developed by OpenAI (GPT-6.2 Sol and GPT-6.2 Astra) were used substantially in this work. Working from problem statements prepared by the authors, these tools produced first drafts of proofs underlying several results, in particular Theorems~\ref{thm:switch}, \ref{thm:typical} and~\ref{thm:ustar} and the results of Sections~\ref{sec:onecount} and~\ref{sec:balance}, together with scripts for the exact computations of Section~\ref{sec:remarks}; they were also used in drafting and editing the text. The authors reviewed, revised and checked these arguments, and reproduced the numerical values of Section~\ref{sec:remarks} by independent computations. Unlike \cite{PDZ1}, the new results of this paper have not been formally verified. AI tools are not authors of this paper. The authors take full responsibility for its entire content, including any errors.


\begin{thebibliography}{99}

\bibitem{ADE18}
A.~Agazzi, A.~Dembo, and J.-P. Eckmann,
\emph{Large deviations theory for Markov jump models of chemical reaction networks},
Ann. Appl. Probab. \textbf{28} (2018), no.~3, 1821--1855. arXiv:1701.02126.

\bibitem{ACK10}
D.~F. Anderson, G.~Craciun, and T.~G. Kurtz,
\emph{Product-form stationary distributions for deficiency zero chemical reaction networks},
Bull. Math. Biol. \textbf{72} (2010), 1947--1970. doi:10.1007/s11538-010-9517-4.

\bibitem{AK18}
D.~F. Anderson and J.~Kim,
\emph{Some network conditions for positive recurrence of stochastically modeled reaction networks},
SIAM J. Appl. Math. \textbf{78} (2018), no.~5, 2692--2713.

\bibitem{DSS05}
C.~R. Doering, K.~V. Sargsyan, and L.~M. Sander,
\emph{Extinction times for birth--death processes: exact results, continuum asymptotics, and the failure of the Fokker--Planck approximation},
Multiscale Model. Simul. \textbf{3} (2005), no.~2, 283--299. arXiv:q-bio/0401016.

\bibitem{FW12}
M.~I. Freidlin and A.~D. Wentzell,
\emph{Random Perturbations of Dynamical Systems}, 3rd ed.,
Grundlehren der mathematischen Wissenschaften, vol.~260, Springer, 2012.

\bibitem{GQ09}
H.~Ge and H.~Qian,
\emph{Thermodynamic limit of a nonequilibrium steady state: Maxwell-type construction for a bistable biochemical system},
Phys. Rev. Lett. \textbf{103} (2009), 148103. arXiv:0904.2056.

\bibitem{GMY13}
A.~N. Gorban, E.~M. Mirkes, and G.~S. Yablonsky,
\emph{Thermodynamics in the limit of irreversible reactions},
Phys. A \textbf{392} (2013), no.~6, 1318--1335. arXiv:1207.2507.

\bibitem{Kel79}
F.~P. Kelly,
\emph{Reversibility and Stochastic Networks},
Wiley, 1979.

\bibitem{Nor97}
J.~R. Norris,
\emph{Markov Chains},
Cambridge University Press, 1997.

\bibitem{OV05}
E.~Olivieri and M.~E. Vares,
\emph{Large Deviations and Metastability},
Encyclopedia of Mathematics and its Applications, vol.~100, Cambridge University Press, 2005.

\bibitem{PDZ1}
S.~Peng, C.~Deng, Y.~Zou, and R.~Li,
\emph{Weakly reversible stochastic mass-action systems are positive recurrent},
preprint, 2026. Lean~4 formalisation: \url{https://doi.org/10.5281/zenodo.24503870}.

\bibitem{PDZ2}
S.~Peng, C.~Deng, Y.~Zou, and R.~Li,
\emph{Weakly reversible mass-action systems have no nontrivial absolute concentration robustness},
preprint, 2026.

\bibitem{SS13}
S.~Sagitov and A.~Shaimerdenova,
\emph{Extinction times for a birth--death process with weak competition},
Lith. Math. J. \textbf{53} (2013), no.~2, 220--234. arXiv:1209.5182.

\bibitem{You93}
H.~P. Young,
\emph{The evolution of conventions},
Econometrica \textbf{61} (1993), no.~1, 57--84.

\end{thebibliography}
\end{document}